\documentclass[11pt,a4paper]{article}
\usepackage[T1]{fontenc}
\usepackage[utf8]{inputenc}
\usepackage{lmodern}
\usepackage[margin=2.6cm]{geometry}
\usepackage{amsmath,amssymb,amsthm}

\usepackage{verbatim}
\usepackage{booktabs}
\usepackage{array}
\usepackage{tikz}
\usetikzlibrary{decorations.pathreplacing,arrows.meta}
\usepackage[colorlinks=true,linkcolor=blue,citecolor=blue,urlcolor=blue]{hyperref}

\newtheorem{theorem}{Theorem}[section]
\newtheorem{proposition}[theorem]{Proposition}
\newtheorem{lemma}[theorem]{Lemma}
\theoremstyle{definition}
\newtheorem{definition}[theorem]{Definition}
\theoremstyle{remark}
\newtheorem{remark}[theorem]{Remark}
\numberwithin{equation}{section}

\newcommand{\R}{\mathbb{R}}
\newcommand{\C}{\mathbb{C}}
\newcommand{\spR}{\mathfrak{sp}(2N,\R)}
\newcommand{\spC}{\mathfrak{sp}(2N,\C)}

\newcommand{\fu}{\mathfrak{u}}
\newcommand{\wb}{\bar w}
\newcommand{\zb}{\bar z}
\newcommand{\tr}{\operatorname{tr}}
\newcommand{\lref}{\lambda_{\mathrm{ref}}}
\newcommand{\lb}{\lambda_b}
\newcommand{\ea}{\varepsilon}   
\newcommand{\Tb}{T_b}
\newcommand{\Phieq}{\Phi_{\mathrm{eq}}}
\newcommand{\Phiex}{\Phi_{\mathrm{ex}}}
\newcommand{\Sf}{\mathsf{S}}       
\newcommand{\Eu}{\mathcal{R}}      

\title{Information Capacity and Orbit Geometry\\ in Flat K\"ahler Geometry}
\author{Carlos Alberto Alcalde\thanks{NXP Semiconductors, Grenoble, France.
\texttt{alcaldecarlos09@gmail.com}. ORCID 0000-0002-4667-8154.}
\and Narbik Manukian\thanks{\texttt{narbikmanukian0@gmail.com}.
ORCID 0009-0002-6609-230X.}}
\date{}

\newcommand{\Sb}{\Sigma_b}
\begin{document}
\maketitle
\tableofcontents
\begin{abstract}
We study N. Manukian's information budget $C=M+\Phi+S$, which divides the
information capacity $C$ of a statistical system into information fixed
by measurement ($M$), information supplied by an accepted physical model
($\Phi$) and entropy ($S$). The budget is static and general. We restrict
it to one computable case and add dynamics: a target whose position and
momentum are registered against a passive background noise, with a
quadratic Hamiltonian whose imaginary part damps it. States are Gaussian
cells on flat phase space, written as amplitudes in the Koopman--Accardi
Hilbert space. Every scale is an area in phase space. A cell postulate
fixes a smallest scale $\lambda_0$ and the zero of entropy, the set-up
fixes a largest scale and the capacity, and a balanced cell has one scale
$\lambda$, which is both its size and the deformation parameter of its
star product. (i) Cells of one scale form a coadjoint orbit of the linear
symplectic group: real Hamiltonians move a cell along its orbit, the
entropy labels the orbits, and $S$ and $M+\Phi$ are proportional to Fisher
distances normal to them. (ii) In Lichnerowicz's form of the classical KMS
condition the conformal factor is the amplitude of the thermal cell, so a
temperature is the size $kT/\Omega$ of a cell. (iii) As the target damps,
its state, seen against the noise, obeys a Fokker--Planck equation whose
diffusion follows from the damping, the smallest scale and the noise.
Damped motion is undamped motion at complex time, and its star
exponential, acting on states from both sides in the product of the
thermal cell, gives the same equation: every state relaxes to the thermal
cell, whose scale, the smallest scale plus the noise, is the deformation
parameter, and the excess information decays to zero. Star products only
transport states: observables stay commuting functions, registered
through instruments without conditioning.
\end{abstract}

\section{Introduction}\label{sec:intro}

Standard presentations introduce the microscopic dynamics first and the statistical description afterward. This separation is mathematically effective, but it leaves the observer's finite precision outside the mechanical description. Here, precision, registered information and residual uncertainty are included from the outset.

The guiding
principle is due to N.~Manukian (Appendix~\ref{app:manukian}), and can be
stated in one sentence:
\begin{quote}
\emph{Every system has a definite information capacity, and that capacity is
always fully accounted for: part of it is fixed by measurement, part is
supplied by the known physics, and the rest is ignorance, which is the
entropy.}
\end{quote}
In symbols,
\begin{equation}\label{eq:budget}
C = M + \Phi + S .
\end{equation}
Equation~\eqref{eq:budget} plays the same role for information that an
energy balance plays for energy: no account can change without another
changing in the opposite direction, unless the capacity itself changes.
We use the language of bookkeeping throughout: $C$ is a \emph{budget}, and
$M$, $\Phi$ and $S$ are the three \emph{accounts} among which it is
distributed. The \emph{set-up} is everything that is fixed before any
state is assigned.

\paragraph{Aim.}
Appendix~\ref{app:manukian} states the principle for general systems and
at one instant: it accounts for the capacity of a given set-up. The body
of the paper does two things with it. First, it restricts the principle
to one system in which every account can be computed: a target whose
position and momentum are registered against a passive background noise, described by Gaussian states and quadratic Hamiltonians, with one
frequency and uniform damping. Second, it adds the dynamics, which the
principle does not contain, and asks how the accounts move while the
state moves. A real Hamiltonian moves the state and leaves every account
unchanged. A Hamiltonian with an imaginary part damps the target and moves the budget: the state contracts to the thermal cell and the excess information decays to zero, at fixed capacity. Nothing is
claimed beyond this restricted case.

\paragraph{Relation to the appendix.}
The appendix is thermodynamic in origin: its entropy, temperature and heat
are those of physical systems in general, and its questions concern
processes that change the capacity. The body of the paper borrows the budget and its
vocabulary, and uses them in a narrower sense. Entropy is a count of
cells, a temperature is the scale of a cell, set by the smallest cell and a background noise, and equilibrium is the thermal cell of
Definition~\ref{def:thermal}. No thermodynamics of a bath is used. So the results of the body illustrate the principle in
one case; they neither prove nor test it in general.
Table~\ref{tab:dictionary} compares the two item by item.

\paragraph{Plan.}
Section~\ref{sec:finite} defines the four accounts for finitely many
states, Section~\ref{sec:oncells} states them for the cells of this paper,
and Section~\ref{sec:thispaper} gives a guiding example and the results.
Section~\ref{sec:setting} sets up phase space, cells and registration.
Sections~\ref{sec:fixed} and~\ref{sec:conformal} treat motions that keep
the scale of a cell and motions that change it, and identify a temperature
with a scale. Section~\ref{sec:budget} proves the budget on cells.
Section~\ref{sec:complex} follows the budget as the physical system interacts with the noise, and
Section~\ref{sec:starrec} derives the same motion from the star product of
one cell. The notions from statistical physics that are needed, the Gibbs
state, relative entropy, free energy, the Fokker--Planck equation and the
fluctuation--dissipation relation, are explained in a few lines where
they first appear. A glossary of terms and a list of symbols are in
Appendix~\ref{app:glossary}. Section~\ref{sec:starrec} ends with readings
of the model that are known from elsewhere (Section~\ref{sec:other}).

\subsection{The equation for finitely many states}\label{sec:finite}

Consider a system with a finite set of possible states,
$\mathcal X=\{1,\ldots,\mathcal N\}$. An observer assigns probabilities
$p_i\ge0$ to these states, with $\sum_ip_i=1$.

\paragraph{Two uses of the word entropy.}
We distinguish two quantities that are commonly called entropy. A
\emph{Boltzmann entropy} is $k$ times the logarithm of the number of
states compatible with a specified physical description. A \emph{Shannon
entropy} is associated with a probability distribution and measures the
uncertainty of that distribution:
\begin{equation}\label{eq:finiteS}
S[p]=-k\sum_{i=1}^{\mathcal N}p_i\log p_i ,\qquad 0\log0=0 ,
\end{equation}
where $k$ is Boltzmann's constant.
In this paper the symbol $S$, without further qualification, denotes
Shannon entropy. The two agree in one case: for the uniform distribution on
$\mathcal N$ states the Shannon entropy is $k\log\mathcal N$. Otherwise
the Shannon entropy is smaller, because a non-uniform distribution says
that some states are more likely than others, and that is a piece of
knowledge. The difference is also visible state by state. Give each state
its \emph{local entropy} $-k\log p_i$, the information that learning
``the state is $i$'' would carry. The Shannon entropy is its mean,
$S[p]=\sum_ip_i\,(-k\log p_i)$. A Boltzmann entropy is the special case in
which the local entropy is the same for every allowed state. Dividing by $k\log2$ counts the entropy in bits, roughly the average number of yes--no questions needed to find the state. When we quote bits below, we report $S/(k\log2)$ and similarly for the other terms. The identity derived below does not depend on how the two
entropies are interpreted physically.

\paragraph{Capacity.}
The information capacity of the set-up is
\begin{equation}\label{eq:finiteC}
C=k\log\mathcal N .
\end{equation}
It depends only on the number of possible states and not on their assigned
probabilities. Always $S[p]\le C$, with equality if and only if
$p_i=1/\mathcal N$ for every $i$. Thus $C$ is the largest Shannon entropy
that an assignment can have. It measures the information that the system
can carry, whereas $S[p]$ measures the uncertainty remaining in the
particular assignment $p$.

\paragraph{Information supplied by a registration.}
Suppose that a registration of values imposes a hard constraint: only the
states of a subset $\mathcal X_a\subseteq\mathcal X$, with
$|\mathcal X_a|=\mathcal N_a$, are compatible with the registered values.
We assume that $p$ is supported on $\mathcal X_a$. This support is taken
as given; how the assignment came to be restricted is a conditioning, and
it is not modelled in this paper. The information supplied by the
registration is
\begin{equation}\label{eq:finiteM}
M=k\log\frac{\mathcal N}{\mathcal N_a},\qquad
C-M=k\log\mathcal N_a .
\end{equation}
The capacity has not changed. The registration has selected a subset whose
Boltzmann entropy is $k\log\mathcal N_a$.

\paragraph{Information supplied by the probability weights.}
Let $u_a$ be the uniform distribution on $\mathcal X_a$. The departure of
$p$ from it is measured by the relative entropy, and we define
\begin{equation}\label{eq:finitePhi}
\Phi=k\,D(p\,\Vert\,u_a)
=k\sum_{i\in\mathcal X_a}p_i\log\bigl(\mathcal N_ap_i\bigr)
=k\log\mathcal N_a-S[p]\ \ge\ 0 ,
\end{equation}
with equality if and only if $p=u_a$. Combining~\eqref{eq:finiteM}
and~\eqref{eq:finitePhi} gives the information budget
\begin{equation}\label{eq:finiteBudget}
C=M+\Phi+S[p] .
\end{equation}
The quantity $M$ measures the reduction of the allowed state space, $\Phi$
measures the departure from the uniform distribution on that space, and
$S[p]$ is the uncertainty left in the assignment. The separation of $M$
from $\Phi$ depends on the model: a constraint may be attributed to a
registration, to a preparation, or to a physical law. The sum
$M+\Phi=C-S[p]$ does not depend on this distinction.

\paragraph{An example.}
Throw a die. The set-up has $\mathcal N=6$ states, so $C=k\log6$. Suppose
it is registered that the result is even. Then $\mathcal N_a=3$ and
$M=k\log2$: one yes--no question has been answered. Suppose further that
the die is known to be loaded, with probabilities
$(\tfrac12,\tfrac14,\tfrac14)$ for the faces $(2,4,6)$. This is knowledge
of the physics of the die. The remaining uncertainty is
$S=\tfrac32k\log2$, and the loading is worth
$\Phi=k\log3-\tfrac32k\log2$. The three accounts add up to
$k\log2+\bigl(k\log3-\tfrac32k\log2\bigr)+\tfrac32k\log2=k\log6=C$. For a
fair die $\Phi=0$, and everything not fixed by the registration is
entropy.

\paragraph{Relative entropy.}
The quantity used to define $\Phi$ will be used throughout. For two
probability distributions $p$ and $q$ on the same states,
\[
D(p\,\Vert\,q)=\sum_ip_i\log\frac{p_i}{q_i}\ \ge\ 0 ,
\]
with equality only if $p=q$. It is called the relative entropy, or
Kullback--Leibler divergence, of $p$ with respect to $q$. It measures how
easily samples drawn from $p$ can be told apart from samples drawn from
$q$. It is not symmetric and it is not a distance, but for nearby
distributions it is half the square of the Fisher distance used in
Section~\ref{sec:budget}. In this paper $q$ is always a reference state,
the uniform distribution or the equilibrium state, and $k\,D(p\Vert q)$ is
the information by which $p$ exceeds that reference. In this finite model, ``information supplied by the physics'' means precisely the nonuniformity of the assigned distribution relative to the uniform distribution on the admissible states.

\paragraph{Equilibrium and excess information.}
So far the physics has not been specified. In this paper it enters in
two ways. The physical system is assumed to be Hamiltonian, quadratic and complex: the
real part moves the target along the classical flow, and the imaginary
part damps it (Section~\ref{sec:complex}). Second, the values are
registered against a background noise. The noise is passive: it does not
act on the target, it adds a random error to each registered value. A
registration records the overlap of the state with a cell around the
registered values (Section~\ref{sec:measured}), and it changes neither the
target nor the noise. So the probabilities that enter the budget are
produced by the motion of the target and by the noise in what is
registered, not postulated.

In the model a target at rest, seen against the noise, has weights of the Gibbs form $e^{-\beta E}$, with $E$ the energy of the Hamiltonian: values of high energy are
exponentially rare, and $\beta$ sets the scale on which they become rare.
We write $\beta=1/kT$ and call $T$ the temperature, as in thermodynamics.
Here it measures the background noise together with the smallest cell. In the model below the scale  $kT/\Omega$ is the size of the cell of a target at rest seen against the noise,
and it is the deformation parameter of the star product that carries the
motion (Section~\ref{sec:metFP}). We call it the
equilibrium distribution, and we now split $\Phi$ into the part that it
already holds and the part that goes beyond it.

Let $E_i$ be the energy of the state $i$. The energies belong to the known
physics: the Hamiltonian gives each state its energy, just as the set-up
gives the set $\mathcal X$ of states. They are not averages, and they are
not measured. The assignment $p$ enters only through its mean energy,
\[
\langle E\rangle_p=\sum_ip_iE_i ,
\]
which is the one average used in what follows. Let $\beta=1/kT$ be an
inverse temperature, and
$\rho_\beta(i)=e^{-\beta E_i}/Z_\beta$, with $Z_\beta$ the normalising
constant, the Gibbs distribution on
$\mathcal X_a$ with the same mean energy as $p$. Such a $\beta$ exists and
is unique when the energies are not all equal and the mean energy of $p$
lies strictly between the smallest and the largest of them; then $\langle E\rangle_{\rho_\beta}$ is strictly decreasing in $\beta$. Since
$\log(\rho_\beta/u_a)$ is an affine function of the energy, its mean is
the same in $p$ and in $\rho_\beta$, and therefore
\begin{equation}\label{eq:finitesplit}
\Phi=\Phi_{\mathrm{eq}}+\Phi_{\mathrm{ex}},\qquad
\Phi_{\mathrm{eq}}=k\,D(\rho_\beta\Vert u_a),\qquad
\Phi_{\mathrm{ex}}=k\,D(p\,\Vert\rho_\beta)=S[\rho_\beta]-S[p]\ \ge\ 0 .
\end{equation}
The equilibrium term $\Phi_{\mathrm{eq}}$ measures the information
contained in the Gibbs distribution relative to the uniform
distribution, while $\Phi_{\mathrm{ex}}$ measures the additional
information in $p$ relative to the Gibbs distribution. The latter
vanishes precisely when $p=\rho_\beta$.

The distinction depends on how the equilibrium distribution is
chosen. In the finite-state construction above, $\rho_\beta$ is
chosen to have the same mean energy as $p$. Since the Gibbs
distribution maximises Shannon entropy at fixed mean energy,
\[
\Phi_{\mathrm{ex}}
=S[\rho_\beta]-S[p]\ge0.
\]
Thus, relaxation at fixed mean energy increases $S[p]$ toward
$S[\rho_\beta]$, while the excess information decreases to zero.

In the covariance-cell model developed below, equilibrium is
defined differently. The reference is a fixed thermal cell
$\rho_b$, whose temperature $T_b$ is determined by the smallest
cell and the background noise, independently of the evolving
state. The mean energy $E$ of the state need not equal the
equilibrium energy $E_b$. Consequently, the excess information
contains an additional energy term:
\[
\Phi_{\mathrm{ex}}
=S_b-S+\frac{E-E_b}{T_b}.
\]
Here relaxation lowers both the mean energy and the entropy
toward their equilibrium values, while $\Phi_{\mathrm{ex}}$
still decreases to zero. The excess therefore measures departure
from equilibrium in both descriptions, even though Shannon
entropy evolves differently.

\subsection{The equation on covariance cells}\label{sec:oncells}

A continuous system has infinitely many states, so they cannot be
counted. The idea of this subsection is to count \emph{cells} instead:
regions of phase space of a definite size, of which a larger region
contains a finite number. The size of the smallest cell then plays the
role of one state, and the logarithm of a ratio of sizes plays the role of
the logarithm of a number of states.

We now pass to Gaussian probability densities on the flat phase space
$\R^{2N}$ of $N$ degrees of freedom. A point is $x=(q,p)$, with positions
$q=(q_1,\dots,q_N)$ and momenta $p=(p_1,\dots,p_N)$, and the symplectic
form is $\omega=\sum_jdq_j\wedge dp_j$. A \emph{shape} is a linear map
$J$ of $\R^{2N}$ with $J^2=-1$ for which
$g_J(u,v)=\omega(u,Jv)$ is a positive inner product; $g_J$ is the metric
of the shape. A centred balanced Gaussian \emph{cell} is described by a
shape $J$ and a positive scale $\lambda$. Its covariance is
$\Sigma=\lambda g_J^{-1}$: the cell is the ellipsoid $g_J(x,x)\le\lambda$,
whose shape is set by $J$ and whose size is set by $\lambda$. The entropy
of a balanced cell depends only on its scale. The word
\emph{balanced} means that the cell has the same size $\lambda$ in every
degree of freedom, so that one number describes its size
(Section~\ref{sec:cells}). For one degree of freedom every Gaussian is
balanced: the cell is an ellipse of area $\pi\lambda$ in the
$(q,p)$-plane, and $J$ records its elongation and its orientation.

\paragraph{The model.}
The rest of the paper concerns one model. Its data are the following, and
everything else is derived from them.
\begin{enumerate}
\item \emph{A Hamiltonian} $H_b=\tfrac\Omega2\,g_b(x,x)$, with $g_b=g_{J_b}$
the metric of a shape $J_b$: $N$ oscillators of one frequency $\Omega$.
This is the Hamiltonian of the target. Its flow turns
every mode at the rate $\Omega$ and preserves $g_b$, so it leaves every
cell of shape $J_b$ unchanged. Other real quadratic Hamiltonians, such as
squeezes or a free motion, are admitted as reversible motions of a cell
(Section~\ref{sec:fixed}), but they play no part in the relaxation.
\item \emph{A damping} of rate $\gamma\ge0$, the same for all modes: the
imaginary part of the Hamiltonian. The motions of the target follow the
damped flow $x\mapsto A_tx$, $A_t=e^{-\gamma t}\Sf_t$, with $\Sf_t$ the
flow of $H_b$, and come to rest. No fluctuating force acts on them. This
is right for a macroscopic target, whose own agitation is negligible
beside the background; it is what Einstein's relation excludes for a
particle in a fluid.
\item \emph{A smallest scale} $\lambda_0$, the finest scale of the description. The target is never described more sharply than a smallest
cell, and at rest it is the smallest cell of the shape $J_b$. The shape is an assumption of the model: among the smallest cells, this is the one that the flow of $H_b$ leaves unchanged. The damping does not contract the smallest cell.
\item \emph{A background noise}, Gaussian, centred, of the same shape
$J_b$ and of covariance $\nu\,g_b^{-1}$. It is \emph{passive}: it does
not act on the target. It adds to each registered value an independent
error, of the same distribution at all times. Its level $\nu\ge0$ is the variance that it
adds in each coordinate in which $g_b$ is standard. We call the source of
the noise the \emph{bath}; nothing else is assumed about it.
\item \emph{An instrument}, a cell of scale $\ea$ through which values are
registered.
\item \emph{A set-up}: a largest scale $\lref$, which with $\lambda_0$ fixes the capacity, as explained next.
\end{enumerate}
With $\lb=\lambda_0+\nu$ the scales are ordered, $\lambda_0\le\lb\le\ea\le\lref$.

\paragraph{The ladder of scales.}
Every scale in this paper is an area in phase space, counted per degree
of freedom: a cell of scale $\lambda$ is an ellipse of area $\pi\lambda$
in each plane $(q_j,p_j)$, and $\lambda$ has the units of an action, those
of Planck's constant. Only ratios of scales enter the budget. The four
scales of the model form a ladder, and the accounts are the logarithms of
its gaps, and they add up to $C=Nk\log(\lref/\lambda_0)$: \begin{equation}\label{eq:ladder}
\lambda_0\ \underset{S_b}{\le}\ \lb\ \underset{\Phieq}{\le}\ \ea\ \underset{M}{\le}\ \lref,
\qquad
S_b=Nk\log\frac{\lb}{\lambda_0},\quad
\Phieq=Nk\log\frac{\ea}{\lb},\quad
M=Nk\log\frac{\lref}{\ea},
\end{equation}
At equilibrium after a registration the budget is read directly on the
ladder. A state of scale $\lambda$ lies between $\lb$ and $\ea$, and its
entropy is $Nk\log(\lambda/\lambda_0)$. We use one name for each scale:
$\lambda_0$ the \emph{smallest scale}, $\nu$ the \emph{noise},
$\lb$ the \emph{thermal scale}, $\ea$ the \emph{instrument scale}, $\lref$
the \emph{reference scale}, and $\lambda$ the scale of a given cell.

\paragraph{Motions, target and state.}
Three objects must be kept apart.
\begin{itemize}
\item A \emph{motion} is a solution of the damped equation, represented by
a point of phase space. The motions of a target enter only through a weight $\rho^\circ$, with covariance $\Sigma^\circ$, which says where the smallest cells that make up the target are placed. It is a mixing weight and not a state, and it may be arbitrarily sharp. A description of the target is never sharper than a smallest cell.
\item The \emph{target} is the motions seen at the smallest scale $\lambda_0$:
the weight $\rho^\circ$ averaged over the smallest cell, with covariance
$\Sigma^\circ+\lambda_0g_b^{-1}$.
So the target is a mixture of smallest cells of the shape $J_b$, centred
at the points $y$ with the weight $\rho^\circ(y)$. The sharpest target is
one smallest cell, and a target at rest is the smallest cell at the
origin.
\item The \emph{state} is the target seen against the noise,
\begin{equation}\label{eq:stateIntro}
\rho=\mathcal T_{\Sb}\,\rho^\circ,\qquad
\Sigma=\Sigma^\circ+\Sb\ \ge\ \Sb,\qquad \Sb=(\lambda_0+\nu)\,g_b^{-1} .
\end{equation}
So the state is a mixture of displaced thermal cells with the same
weight, $\rho(x)=\int\rho^\circ(y)\,\rho_b(x-y)\,dy$.
\end{itemize}
Here $\mathcal T$ denotes a Gaussian average (Section~\ref{sec:measured}).
Everything in the budget, the cells, their entropy and the accounts,
refers to states. A state is never smaller than $\Sb$: for a cell of the shape $J_b$, $\lambda\ge\lb$. Without noise, $\nu=0$,
the state is the target.

\begin{definition}[Thermal cell]\label{def:thermal}
The \emph{thermal cell} of the model is the balanced cell $(J_b,\lb)$: the
centred Gaussian of covariance $\Sb=\lb\,g_b^{-1}$, with density $\rho_b$.
It has the shape of the Hamiltonian, its scale $\lb=\lambda_0+\nu$ is the smallest scale plus the noise, and it is the state of a target at rest. Its
\emph{temperature} is defined by
\[
T_b:=\frac{\Omega\,\lb}{k}.
\]
\end{definition}
The definition uses no thermodynamics: $T_b$ is the smallest scale and the noise together, written in units of energy. It is never below its value $\Omega\lambda_0/k$ without noise. Three statements, proved later, justify the
name, and each of them characterises the same cell.
\begin{enumerate}
\item[(a)] It is the Gibbs state of the Hamiltonian,
$\rho_b\propto e^{-H_b/kT_b}$ (Proposition~\ref{prop:kms}).
\item[(b)] It is the state to which every state tends as the target comes to rest, and the only stationary one (Theorem~\ref{thm:motion}).
\item[(c)] It is the idempotent of the star product $\star_{\lb}$, whose
star exponential carries the damped motion, and whose deformation parameter is $\lb$
(Theorem~\ref{thm:star}, Proposition~\ref{prop:FPderived}).
\end{enumerate}
We use one name throughout. The \emph{thermal cell} is this state; the
words equilibrium and Gibbs state, applied to cells, mean the same state.
The \emph{bath} is the source of the noise, of level $\nu$. The damping acts on the target whether or not values are registered. The noise and the instrument enter only what is registered, and neither changes the target (Section~\ref{sec:measured}).

The entropy of a continuous density depends on the unit of phase-space
volume. We fix it by introducing a smallest admissible scale
$\lambda_0>0$ and giving the smallest cell entropy zero. There is no
uniform probability density on $\R^{2N}$, so its role is played by a
largest cell, of a reference scale $\lref$ fixed by the set-up, for example by the range over which values can be registered. Then,
for
$\lambda_0\le\lambda\le\lref$,
\begin{equation}\label{eq:flatAccounts}
S=Nk\log\frac{\lambda}{\lambda_0},\qquad
C=Nk\log\frac{\lref}{\lambda_0},\qquad
M+\Phi=Nk\log\frac{\lref}{\lambda} .
\end{equation}
The budget is the additivity of a logarithm. The geometry developed below
gives an invariant meaning to its two terms. The count is the one
announced above: the volume of a cell is proportional to $\lambda^N$, so
a cell of scale $\lambda$ contains $(\lambda/\lambda_0)^N$ smallest cells
and the reference cell contains $(\lref/\lambda_0)^N$ of them. The
entropy is $k$ times the logarithm of the first number and the capacity is $k$ times the logarithm of the second. These are effective counts: they are exact for ratios of Gaussian volumes, which is all the budget uses. A count of cells treats every cell inside the region alike, whereas a Gaussian, and in particular the Boltzmann distribution, makes some points more probable than others. As in Section~\ref{sec:finite}, the entropy $S$ is the mean of a
local entropy. For the thermal cell it is
$\mathcal S_b(x)=S_b+\bigl(H_b(x)-E_b\bigr)/T_b$: below $S_b$ at low
energy, above it at high energy, with mean $S_b$
(Section~\ref{sec:budget}). The count of cells is recovered on the shell of
typical energies. The capacity itself is not intrinsic to the state: it depends on the two conventions $\lambda_0$ and $\lref$ of the set-up.

\paragraph{Registration on cells.}
We read a registration on cells as in Section~\ref{sec:finite}: it restricts which states are admissible, and it leaves the capacity unchanged. Three levels are kept apart throughout: the \emph{global set-up}, given by $\lambda_0$ and $\lref$; the \emph{registered admissible family}, given by the instrument scale $\ea $; and the \emph{assigned state}, a cell $(J,\lambda)$ within that family. Values are registered through an instrument, a cell of scale
$\ea $ with $\lambda_0\le\ea \le\lref$
(Section~\ref{sec:measured}). After the registration the admissible cells
are those with $\lambda\le\ea $. This is a condition on scales; for cells of the same shape it means that the cell fits inside the instrument cell, but in general it is not a containment of ellipses. The
instrument cell plays the role of the allowed subset $\mathcal X_a$, and
\begin{equation}\label{eq:flatM}
M=Nk\log\frac{\lref}{\ea },\qquad
C-M=Nk\log\frac{\ea }{\lambda_0},\qquad
\Phi=Nk\log\frac{\ea }{\lambda}\ \ge\ 0 .
\end{equation}
Thus $C-M$ is the entropy of the instrument cell, as $k\log\mathcal N_a$
is the entropy of $\mathcal X_a$, and $\Phi=(C-M)-S$ as in~\eqref{eq:finitePhi}. Algebraically $\Phi$ is a remainder; it is information supplied by the physics only when the assigned state is fixed by an accepted physical model, such as the thermal cell. Without a registration, $\ea =\lref$ and
$M=0$. In this reading a registration constrains the set-up, not the
state: it changes which cells are admissible, and nothing in the dynamics
of this paper changes it again. How a given state comes to satisfy the
constraint is a conditioning, which is not modelled.

\paragraph{The reference range is a set-up condition.}
The condition $\lambda\le\lref$ is imposed on the initial state. The
dynamics then keeps it: as the target damps, the state contracts toward
the thermal cell, and a state contained in the reference cell stays
contained (Section~\ref{sec:motion}).

\paragraph{The thermal cell in the budget.}
For a quadratic energy $H$ the Gibbs density $e^{-H/kT}$ is a Gaussian,
hence a cell, and its size grows with the temperature
(Section~\ref{sec:kmscell}). This is the bridge between thermodynamics and
the geometry of cells: on cells, a temperature is a size. For the thermal
cell of Definition~\ref{def:thermal},
\begin{equation}\label{eq:thermalIntroduction}
\lb=\frac{kT_b}{\Omega},\qquad
S_b=Nk\log\frac{\lb}{\lambda_0},\qquad
\Phi_{\mathrm{eq}}=C-M-S_b=Nk\log\frac{\ea }{\lb}.
\end{equation}
The condition $\lb\le\ea $ is the operational regime assumed in this model: the instruments are coarser than the background noise, so a registration cannot see inside it. Under this condition the thermal cell is compatible with every registration, and a registration never leaves the observer knowing more than equilibrium allows. Registrations that resolve the noise itself have $\ea <\lb$; describing them requires the conditioning that this paper does not treat. Here $S_b$ is the entropy of the
thermal cell. The excess of a cell is its relative entropy to the thermal
cell. Let $E$ and $E_b$ be the mean energies of $H_b$ in the cell and in
the thermal cell. For a cell of the shape of the thermal cell, $E=N\Omega\lambda$,
$E_b=N\Omega\lb$, and
\begin{equation}\label{eq:flatExcess}
\Phi_{\mathrm{ex}}
=Nk\Bigl(\frac{\lambda}{\lb}-1-\log\frac{\lambda}{\lb}\Bigr)
=S_b-S+\frac{E-E_b}{T_b}\ \ge\ 0 ,
\end{equation}
and a cell of another shape has a further non-negative term
(Theorem~\ref{thm:budget}). Consequently
\begin{equation}\label{eq:heatTermIntroduction}
\Phi=C-M-S=\Phi_{\mathrm{eq}}+\Phi_{\mathrm{ex}}-\frac{E-E_b}{T_b} .
\end{equation}
The finite-state split $\Phi=\Phi_{\mathrm{eq}}+\Phi_{\mathrm{ex}}$ holds
exactly only when the cell has the energy of the thermal cell. Otherwise the two
sides differ by an energy term. It has a simple meaning. Since covariances add, $E-E_b$ is the mean energy of the motions: the energy of the target above its energy at rest. The damping removes it, and $(E-E_b)/T_b$ is that energy divided by the temperature of the thermal cell. Multiplied by $T_b$, $\Phi_{\mathrm{ex}}=(S_b-S)+(E-E_b)/T_b$ is the \emph{free energy} $E-T_bS$ of the cell above its equilibrium value.

As the target damps, every state tends to the thermal cell, and its relative entropy to the thermal cell decreases to zero. Since a state is never smaller than the thermal cell, its entropy decreases too, to $S_b$.

\paragraph{Standing assumptions.}
For reference, the results of the paper rest on these assumptions.
\begin{enumerate}
\item \emph{Cell postulate} (the central axiom): every admissible covariance
satisfies $\Sigma+i\lambda_0P\ge0$, with one universal classical scale $\lambda_0$. It is imposed on every probability description, of the target as of the state. A single motion, like a point, is not a state.
\item \emph{Set-up}: a reference scale $\lref$ fixes the capacity; the
budget applies while the state stays within this range.
\item \emph{Registration}: a constraint $\lambda\le\ea $ on the
admissible cells, without conditioning.
\item \emph{Regime}: $\lambda_0\le\lb\le\ea \le\lref$, instruments
coarser than the background noise.
\item \emph{Model}: flat phase space, quadratic Hamiltonians, accounts stated for balanced Gaussian cells, one frequency, a uniform damping of the motions with no fluctuating force on them, and a smallest cell and a passive noise of the shape of the Hamiltonian.
\item \emph{Star products}: transport algebras for states only, never
products of observables.
\end{enumerate}

\subsection{Questions, example and results}\label{sec:thispaper}

The finite-state identity is static. Gaussian covariance cells are the
simplest continuous setting in which the states, their entropy, their
Hamiltonian motion and their relaxation can all be calculated explicitly,
and there the identity acquires a geometric and a dynamical form.
The space of balanced cells is
\begin{equation}\label{eq:spaceOfBalancedCells}
\bigl(\operatorname{Sp}(2N,\R)/\operatorname{U}(N)\bigr)\times(0,\infty)
\ \ni\ (J,\lambda) .
\end{equation}
The shape $J$ records how the cell is elongated and oriented. The scale
$\lambda$ is its size and, after normalisation by $\lambda_0$, its
entropy. The paper asks three questions.
\begin{enumerate}
\item Which motions preserve the scale and the entropy?
\item Which motions change the scale?
\item How does the state move toward the thermal cell as the target damps?
\end{enumerate}
Sections~\ref{sec:fixed}, \ref{sec:conformal} and~\ref{sec:complex}
answer them in turn, and Section~\ref{sec:starrec} answers the third a
second time, from the star product of one cell.

\paragraph{A guiding example.}
Consider one harmonic oscillator of frequency $\Omega$, with energy
$H=\tfrac\Omega2(q^2+p^2)$ in scaled coordinates, whose position and
momentum are registered against a background noise. Four scales enter.
The smallest cell $\lambda_0$ is the finest scale allowed in the description, fixed once for all states; in classical physics it has no
other origin. The reference cell $\lref$ is the range of the set-up. The
instrument cell $\ea$ is the cell through which values are registered,
with $\lambda_0\le\ea\le\lref$. The thermal cell is the smallest cell with the noise added, $\lb=\lambda_0+\nu$. In the regime assumed here the instrument is coarser
than the noise, $\ea\ge\lb$.

A state is an ellipse in the $(q,p)$-plane whose area is proportional to
its scale $\lambda$. Its entropy, $S=\log_2(\lambda/\lambda_0)$ bits, is
what the state leaves undetermined. The known information,
$\log_2(\lref/\lambda)$ bits, is the rest. The flow of $H$ rotates the
ellipse, and other quadratic Hamiltonians squeeze it. The shape changes,
but the area and the entropy do not: reversible motion neither creates nor
destroys information.

A target at rest is a smallest cell, and against the noise it registers as a circle of scale $\lb=\lambda_0+\nu=kT_b/\Omega$, the thermal cell. Its entropy is $\log_2(\lb/\lambda_0)$ bits. For example, take a noise $\nu=63\,\lambda_0$, so that $\lb=2^6\lambda_0$, an instrument cell four times
the thermal cell, $\ea=2^8\lambda_0$, and a range $\lref=2^{24}\lambda_0$.
The capacity is $24$ bits. The registration fixes $M=\log_2(\lref/\ea)=16$
bits. The thermal state leaves $S=6$ bits undetermined, and the physics
supplies the remaining $\Phi=\log_2(\ea/\lb)=2$ bits, the knowledge that
the state is thermal and not merely somewhere in the instrument cell. The
budget reads $24=16+2+6$.

Now let the target move, with friction at rate $\gamma$ and frequency
$\Omega_0$: $\ddot q+2\gamma\dot q+\Omega_0^2q=0$. The motion splits into
a Hamiltonian motion of frequency $\Omega$, with
$\Omega^2=\Omega_0^2-\gamma^2$, and a uniform contraction. The ellipse
that the Hamiltonian part preserves is slightly tilted; it is the shape
$J_b$, and the noise is taken of that shape. Friction brings the motions to rest, and the target to a smallest cell. The state, target plus noise, shrinks toward the
thermal cell and never below it: for a cell of the shape $J_b$
\begin{equation}\label{eq:introductionScaleRelaxation}
\lambda(t)=\lb+\bigl(\lambda(0)-\lb\bigr)e^{-2\gamma t},\qquad
\lambda(0)\ge\lb .
\end{equation}

The simplest case is the sharpest target that the description allows, a smallest cell, displaced to a point $a$ of the plane. Its state is the thermal cell centred at $a$. Its entropy is that
of the thermal cell, and what is known beyond equilibrium is where the
target is:
\begin{equation}\label{eq:introSNR}
\Phi_{\mathrm{ex}}=k\,\frac{g_b(a,a)}{2\lb}=\frac{E-E_b}{T_b} ,
\end{equation}
the energy of the displacement divided by the temperature of the thermal cell, a signal-to-noise ratio. The target spirals to rest,
$a(t)=e^{-\gamma t}\Sf_ta$, and the excess decays with it,
$\Phi_{\mathrm{ex}}(t)=e^{-2\gamma t}\,\Phi_{\mathrm{ex}}(0)$
(Section~\ref{sec:motion}).

\begin{table}[ht]
\centering\small
\renewcommand{\arraystretch}{1.2}
\begin{tabular}{@{}>{\raggedright\arraybackslash}p{0.07\textwidth}>{\raggedright\arraybackslash}p{0.22\textwidth}>{\raggedright\arraybackslash}p{0.17\textwidth}>{\raggedright\arraybackslash}p{0.44\textwidth}@{}}
\toprule
Scale & Kind & Fixed by & Role \\
\midrule
$\lambda_0$ & smallest scale & the description & the smallest cell and
the smallest deformation parameter; the unit of entropy \\
$\lref$ & largest scale & the set-up & the reference cell;
$C=Nk\log(\lref/\lambda_0)$ \\
$\lambda$ & scale of a cell & the assigned state & the size of the cell,
$S=Nk\log(\lambda/\lambda_0)$, and the deformation parameter of its star
product $\star_\lambda$ \\
$\lb$ & smallest scale plus noise & $\lambda_0$ and the bath & the thermal scale, $\lb=\lambda_0+\nu$, $T_b=\Omega\lb/k$;
the smallest state; the product $\star_{\lb}$ carries the relaxation \\
$\ea$ & smoothing & the instrument & the cell through which values are
registered; $C-M=Nk\log(\ea/\lambda_0)$ \\
\bottomrule
\end{tabular}
\caption{The scales of the paper. $\lambda_0$ and $\lref$ set the stage;
$\lambda$ is both the size of a cell and the deformation parameter of its
star product.}
\label{tab:scales}
\end{table}

\paragraph{One scale, two roles.}
The setting is deliberately narrow: quadratic Hamiltonians, real or
complex, Gaussian states, and their amplitudes in the Koopman--Accardi
Hilbert space \cite{Accardi,Koopman}. Two scales set the stage, the
smallest cell $\lambda_0$ and the reference cell $\lref$, and between them
one number $\lambda$ does two jobs. It is the size of a cell, and it is
the deformation parameter of the star product $\star_\lambda$ of that
cell, the scale of the Poisson bracket in
$[F,G]_{\star_\lambda}=i\lambda\{F,G\}+\dots$: the cell is the idempotent
of its own product \cite{Cells}. A dissipative transport uses one product,
$\star_{\lb}$, for states of every scale $\lambda$, and a state is
stationary exactly when it is the idempotent of that product. So two products must be kept apart: each cell has its own product $\star_\lambda$, of which it is the idempotent, but every state moves by the product $\star_{\lb}$ of the thermal cell.
Section~\ref{sec:metFP} shows that this cell is the thermal cell, so that the thermal scale and the deformation parameter of the
transport coincide. Four conditions are used, and they are the
restriction of this paper: (1) the Hamiltonian and the damping have one
shape $J_b$; (2) all modes have one frequency $\Omega$; (3) the damping
rate $\gamma$ is the same for all modes; (4) the complex Hamiltonian is
therefore a complex multiple of one element, the central element of the
cell. With several frequencies the Gibbs state has the symplectic
eigenvalues $kT/\Omega_j$; it is not balanced, and no single deformation
parameter fits it. The instrument scale $\ea$ is of another kind: a
smoothing, not a deformation.

\paragraph{Main results.}
\begin{enumerate}
\item \emph{Entropy is constant on coadjoint orbits, and the budget is
additive across them.} The covariance of a cell is the mean of the moment
map of the linear symplectic action, and real quadratic Hamiltonians move
it on a coadjoint orbit. The balanced cells of one scale form one orbit, and the entropy labels these orbits: on them it is a Casimir function. The scale direction is orthogonal to the orbits in the Fisher metric, and $S$ and $M+\Phi$ are proportional to the two Fisher distances along it (Proposition~\ref{prop:orbit},
Theorem~\ref{thm:budget}, Proposition~\ref{prop:orthogonal}).
\item \emph{A temperature is a cell size.} In Lichnerowicz's conformal form
of the classical KMS condition, the conformal factor is the amplitude of
the thermal cell, and $\lambda=kT/\Omega$. Within the classical model, the cell postulate
therefore truncates the admissible thermal family below at $T_0:=\Omega\lambda_0/k$
(Theorem~\ref{thm:lich}, Proposition~\ref{prop:kms}).

Results 1 and 2 are statements about the same quantity, the size
$\lambda$ of a cell. By result 1 the entropy of any state is set by its
size; by result 2 a temperature $T$ fixes one particular size,
$\lb=kT/\Omega$. So a temperature selects one
orbit, the \emph{thermal orbit}, whose entropy
$S_b=Nk\log(\lb/\lambda_0)$ is the entropy of $N$ classical
oscillators at temperature $T$. A state is a target seen against the noise, so it is never smaller than the thermal cell: every other state lies on a larger orbit, or is displaced from the centre, and is out of equilibrium. Result 3 says how it is brought to the thermal cell.
\item \emph{The target damps; the noise blurs what is registered.} The
imaginary part of the Hamiltonian damps the motion of the target,
$x(t)=A_tx(0)$. The background noise is passive. It does not act on the
target; it adds to each registered value an independent Gaussian error. The description of the target is never sharper than the smallest cell, and the damping cannot contract that either. So the state at time $t$ is the transported distribution $\rho^\circ$ of the motions, averaged over the thermal cell $\Sb$, which holds the smallest cell and the noise,
\[
\rho_t=\mathcal T_{\Sb}\,(A_t)_*\rho^\circ .
\]
This family is a Markov semigroup on states: with
$V_t=(1-e^{-2\gamma t})\Sb$,
\[
\rho_t=\mathcal T_{V_t}\,(A_t)_*\rho_0 ,
\]
and its generator is the Fokker--Planck equation with the diffusion
tensor $D=\gamma\Sb$. The reason is simple. Damping contracts the whole state, including the share of the smallest cell and the noise that it already contains, and that share is present again, undiminished, at the next registration. The same
equation describes a Brownian particle, on which the noise acts as a
fluctuating force and $D=\gamma\Sb$ is Einstein's relation between
fluctuation and dissipation. Here nothing is imposed and the noise moves
nothing: the relation follows from the damping, the smallest cell and the noise. As
the target comes to rest the state contracts to the thermal cell. The cell postulate is preserved, for the target and for the state. The excess information, the free energy above
equilibrium divided by the temperature, decreases to zero
(Propositions~\ref{prop:markov} and~\ref{prop:passive},
Theorem~\ref{thm:motion}).
\item \emph{The semigroup of result 3 arises from the star product of a cell, and the thermal scale is its deformation parameter.} In result 3 the smallest cell and the noise are put in as a blur of scale $\lb$. Here they come with the product. Without noise it is the product $\star_{\lambda_0}$ of the smallest cell, which carries the target itself. Uniform damping is undamped motion at a complex time.
The star exponential of the complex Hamiltonian acts as a propagator on
states, from the left and the right. Its semigroup law is the product rule of star exponentials, a consequence of the associativity of the star product; once the transport is written for densities, this law becomes the Markov property. Written for the density, the transport
is the Fokker--Planck equation with the fluctuation--dissipation relation
built in, and under the four conditions above the deformation parameter of the product is the thermal scale. What the algebra transports is the generating function of the motions, which follow the damped flow alone; the smallest cell and the noise are in the product (Theorem~\ref{thm:star}, Propositions~\ref{prop:FPderived} and~\ref{prop:generating}).
\end{enumerate}
Several topics that the construction touches are left to a continuation
\cite{PaperII}: a noise bound for general diffusions, the separation of the
deformation parameter from the instrument covariance and the temperature,
the detailed comparison with the dissipative star product of Dito and Turrubiates~\cite{Dito}, a picture in which the entropy of the bath is a
variable, and an example with a signal of definite rank.

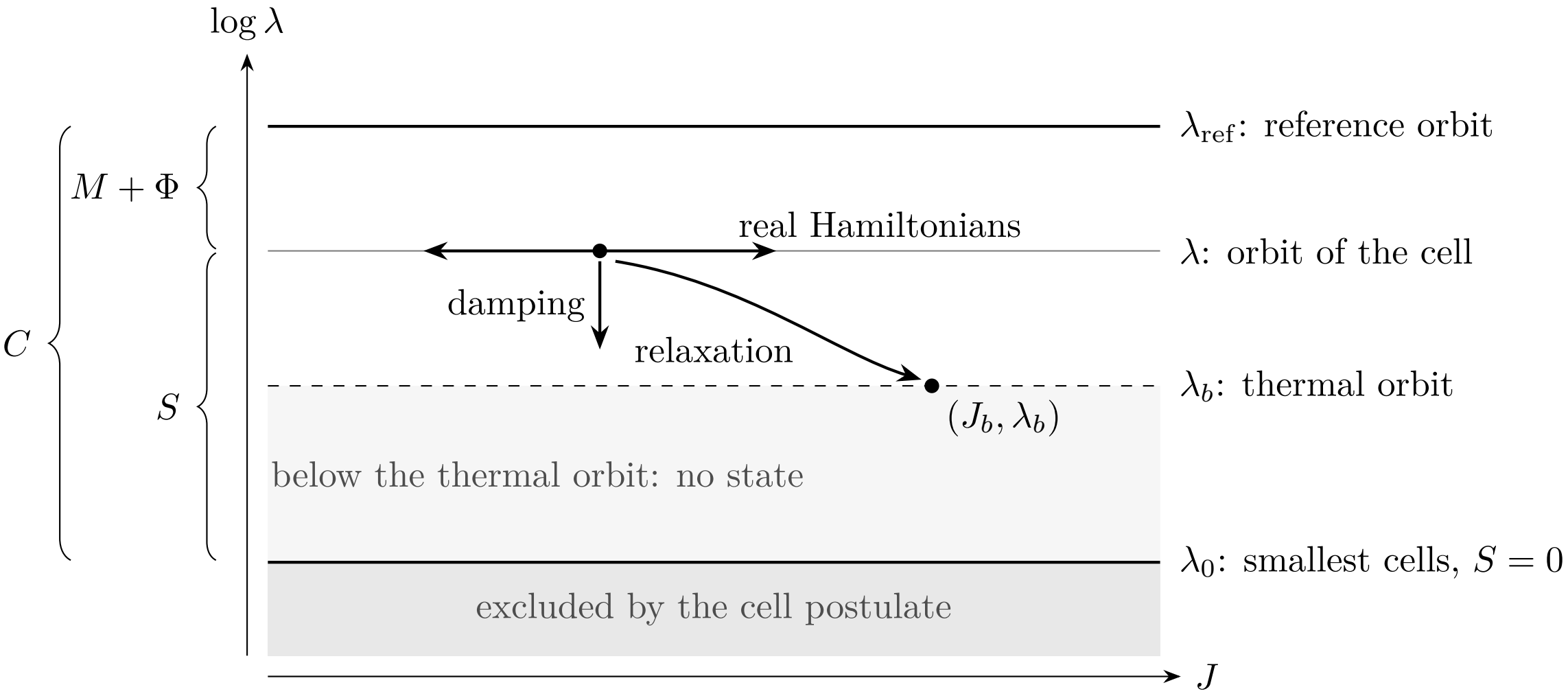
\begin{figure}[ht]
\centering
\begin{tikzpicture}[>=Stealth, font=\small]
  \fill[gray!18] (0,-0.9) rectangle (8.6,0);
  \node[gray!60!black] at (4.3,-0.45) {excluded by the cell postulate};
  \fill[gray!7] (0,0) rectangle (8.6,1.7);
  \node[gray!60!black] at (2.6,0.85) {below the thermal orbit: no state};
  \draw[thick] (0,0) -- (8.6,0);
  \draw[dashed] (0,1.7) -- (8.6,1.7);
  \draw[thick] (0,4.2) -- (8.6,4.2);
  \draw[gray] (0,3.0) -- (8.6,3.0);
  \node[right] at (8.65,0) {$\lambda_0$: smallest cells, $S=0$};
  \node[right] at (8.65,1.7) {$\lb$: thermal orbit};
  \node[right] at (8.65,3.0) {$\lambda$: orbit of the cell};
  \node[right] at (8.65,4.2) {$\lref$: reference orbit};
  \draw[->] (-0.2,-0.9) -- (-0.2,4.9) node[above] {$\log\lambda$};
  \draw[->] (0,-1.1) -- (8.8,-1.1) node[right] {$J$};
  \fill (3.2,3.0) circle (2pt);
  \fill (6.4,1.7) circle (2pt) node[below right] {$(J_b,\lb)$};
  \draw[<->,thick] (1.5,3.0) -- (4.9,3.0);
  \node[above] at (5.9,3.0) {real Hamiltonians};
  \draw[->,thick] (3.2,2.9) -- (3.2,2.05) node[midway,left] {damping};
  
  \draw[->,thick] (3.35,2.9) .. controls (4.6,2.7) and (5.5,2.0) .. (6.3,1.76);
  \node at (4.3,2.05) {relaxation};
  \draw[decorate,decoration={brace,amplitude=5pt}] (-0.5,0.02) -- (-0.5,2.98)
     node[midway,left=6pt] {$S$};
  \draw[decorate,decoration={brace,amplitude=5pt}] (-0.5,3.02) -- (-0.5,4.2)
     node[midway,left=6pt] {$M+\Phi$};
  \draw[decorate,decoration={brace,amplitude=6pt}] (-1.9,0.02) -- (-1.9,4.2)
     node[midway,left=7pt] {$C$};
\end{tikzpicture}
\caption{The orbit picture. Each horizontal line is a coadjoint orbit: the
cells of one scale, and so of one entropy. The information budget is read
on the vertical axis. Real Hamiltonians move a cell along its orbit. The damping of the target moves the state down, to the thermal cell. No state lies below the thermal orbit, because every state contains the smallest cell and the noise; the target alone, without the noise, may lie there.}
\label{fig:orbits}
\end{figure}

\paragraph{Two conventions.}
Two choices of language hold throughout, and the results depend on them.

\emph{The star product transports states.} The states of this paper are
classical probability densities, and observables are ordinary commuting
functions whose means are ordinary integrals. A cell also determines a
star product~\cite{Cells}. Here it is used only as a transport algebra:
\begin{quote}
The star product transports classical probability states. It is not used
as a noncommutative product of physical observables.
\end{quote}
Turning it into the product of observables would be the step to
deformation quantisation, and that step is not taken. What is transported
is an amplitude: the square root $\sqrt\rho$ for reversible
motion~\cite{Accardi,Koopman}, and under dissipation the ratio of the state to the thermal cell (Section~\ref{sec:staraction}).

\emph{A measurement registers; it does not condition.} A measurement is
the registration of values through an instrument, a Gaussian cell of shape $J_a$, scale $\ea $ and covariance
$\Sigma_a=\ea g_{J_a}^{-1}$. What is registered
is an ordinary overlap of the state with the instrument cell. Conditioning
would update the state after a value has been observed. It is required in
a complete theory of inference, but it is not studied here. When a cell
contracts in this paper, it does so through a physical dynamics and not
through an inferential update.

\paragraph{Scope and sources.}
The phase space is flat, the Hamiltonians are quadratic, and the states
are Gaussian. The original formulation (Appendix~\ref{app:manukian}) looks for
organisation, $\Delta\Phi>0$, in processes that change the capacity, under
the law $\Delta C\ge0$. Here the set-up and the capacity are fixed, and
only the accounts move. So $\Delta C\ge0$ holds with equality, and the reading of
$\Delta\Phi$ as organisation is not tested. Processes that change the
capacity belong to the continuation of that programme and are not
modelled. Table~\ref{tab:dictionary} lists what is common to the two.
Covariance cells and their star products are taken from \cite{Cells}, the reading of a scale as an inverse central charge and of the star exponential through the K\"ahler potential from \cite{Spherical}, the
Siegel space as a statistical manifold from \cite{GSI}, the conformal form
of the classical KMS condition from \cite{Lich,BFLS}, and the two-bracket
formalism from \cite{Morrison}.

\section{Setting: phase space, cells and measurements}\label{sec:setting}

This section fixes the objects of the paper: phase space and its two
brackets, the cells, the two ways of writing a state, what an instrument
registers, and the smallest cell. A reader who wants only the budget needs three formulas from it: the
cell~\eqref{eq:cell}, the measurement~\eqref{eq:smooth} and the
entropy~\eqref{eq:entropy}.

\subsection{Phase space}\label{sec:phase}

Phase space is $\R^{2N}$, with points $x=(q,p)$ and symplectic form
$\omega=\sum_jdq_j\wedge dp_j$. Its inverse is the Poisson tensor
$P=\omega^{-1}$, and the Poisson bracket is
\[
\{f,g\}=P(df,dg)=\sum_j\bigl(\partial_{q_j}f\,\partial_{p_j}g
-\partial_{p_j}f\,\partial_{q_j}g\bigr),\qquad \{q_j,p_k\}=\delta_{jk}.
\]
The flat metric of $\R^{2N}$ gives a second, symmetric bracket, which we
call the \emph{metric bracket}:
\[
(f,g)=\sum_j\bigl(\partial_{q_j}f\,\partial_{q_j}g
+\partial_{p_j}f\,\partial_{p_j}g\bigr).
\]
The Poisson bracket generates Hamiltonian flows, $\dot f=\{f,H\}$, which
preserve the volume of phase space. The metric bracket generates gradient
flows, $\dot f=-(f,G)$, which descend the function $G$. Damped motion uses
both (Section~\ref{sec:cartan}).

We also use the complex coordinates and the flat potential
\begin{equation}\label{eq:coords}
z_j=\tfrac{1}{\sqrt2}\,(q_j-ip_j),\qquad
\varphi=\sum_j \zb_j z_j=\tfrac12\sum_j\bigl(q_j^2+p_j^2\bigr).
\end{equation}
For the oscillator of the guiding example, $\varphi$ is the energy divided
by $\Omega$. This $z$ is the complex conjugate of the coordinate called $z$
in \cite{Cells}, where $z=(q+ip)/\sqrt2$; all formulas below are written in
the convention~\eqref{eq:coords}.

\subsection{Covariance cells}\label{sec:cells}

A Gaussian state is not a point of phase space. It is described by its
centre and by its covariance tensor $\Sigma$. By Williamson's
theorem~\cite{Williamson}, a linear canonical change of coordinates brings
every covariance to the diagonal form
\[
\Sigma\ \longmapsto\ \operatorname{diag}(\sigma_1,\dots,\sigma_N,\sigma_1,\dots,\sigma_N),
\qquad \sigma_j>0 .
\]
The numbers $\sigma_j$ are the \emph{symplectic eigenvalues}. In the normal-mode coordinates that diagonalise $\Sigma$ they are the common variance of $q_j$ and $p_j$, and no canonical transformation
$\Sigma\mapsto \Sf\Sigma\Sf^T$, $\Sf\in Sp(2N,\R)$, can change them. They
are not the ordinary eigenvalues of $\Sigma$, which a canonical
transformation does change: a squeeze makes one ordinary eigenvalue large
and another small, while the product of the two, the area of the ellipse,
stays fixed.

\begin{definition}
A covariance is a \emph{balanced cell of scale $\lambda>0$} if all its
symplectic eigenvalues equal $\lambda$.
\end{definition}

A balanced cell is the same object as a compatible complex structure $J$, a
positive Lagrangian polarization, and a K\"ahler metric $g_J$ \cite{Cells}:
\begin{equation}\label{eq:cell}
\Sigma=\lambda\,g_J^{-1},\qquad g_J(u,v)=\omega(u,Jv).
\end{equation}
We write a cell as the pair $(J,\lambda)$: a shape and a size. As a region
of phase space it is the ellipsoid $g_J(x,x)\le\lambda$, $x=(q,p)$. At
fixed $\lambda$ the shapes form the Siegel space $Sp(2N,\R)/U(N)$
\cite{Siegel}.

\paragraph{In the example.}
For one oscillator every covariance is balanced. The cell is an ellipse of
area $\pi\lambda$. Its shape $J$ is a point of the hyperbolic plane, and it
records how elongated the ellipse is and in which direction.

\subsection{Classical states: the density and the amplitude of a cell}
\label{sec:states}

The state attached to a cell is the centred Gaussian probability density
whose covariance is the cell. Since $\det g_J=1$,
\begin{equation}\label{eq:celldensity}
\rho_{J,\lambda}(x)=\frac{1}{(2\pi\lambda)^{N}}
\exp\Bigl(-\frac{g_J(x,x)}{2\lambda}\Bigr),
\qquad \int_{\R^{2N}}\rho_{J,\lambda}\,dq\,dp=1 .
\end{equation}
We call it the \emph{density of the cell}. Its exponent is Calabi's diastasis of the flat K\"ahler metric, $D_J(x,y)=\tfrac12g_J(x-y,x-y)$: the cell centred at $a$ is $e^{-D_J(x,a)/\lambda}$ up to normalisation, and the relative entropy of two translates of a cell is $k\,D_J(a,a')/\lambda$, the diastasis counted in units of the scale \cite{Spherical}. For the standard complex
structure, $g_J(x,x)=2\varphi$ and
\begin{equation}\label{eq:stddensity}
\rho_{\lambda}=\frac{1}{(2\pi\lambda)^{N}}\,e^{-\varphi/\lambda},
\qquad
\langle q_j^2\rangle=\langle p_j^2\rangle=\lambda,\qquad
\langle \varphi\rangle=N\lambda .
\end{equation}
Thus the scale is the variance of each coordinate.

Following Accardi~\cite{Accardi}, the same state is represented in the
Hilbert space $L^2(\R^{2N})$ by its positive square root, the
\emph{amplitude of the cell},
\begin{equation}\label{eq:cellamplitude}
\psi_{J,\lambda}=\sqrt{\rho_{J,\lambda}}
=\frac{1}{(2\pi\lambda)^{N/2}}
\exp\Bigl(-\frac{g_J(x,x)}{4\lambda}\Bigr).
\end{equation}
It is a unit vector, and it carries the same information as the density. A
cell may be centred at any point $a$; we write $\rho_{J,\lambda}^{\,a}$ and
$\psi_{J,\lambda}^{\,a}$ for the translated density and amplitude.

\paragraph{Probability densities and probability amplitudes.}
A state therefore has two descriptions, and the paper uses each where it
is natural. The \emph{probability density} $\rho$ gives probabilities and
means directly: the probability of a region of phase space is the
integral of $\rho$ over it, and the mean of a function $f$ is
$\int f\rho$. The \emph{probability amplitude} $\psi=\sqrt\rho$ is a unit
vector in the Hilbert space $L^2(\R^{2N})$, in the same sense as a wave
function in quantum theory; the amplitude of a cell is a coherent state on phase space \cite{Cells}, in the sense of a Gaussian unit vector in $L^2(\R^{2N})$; no Born rule and no operator observables are attached to it. Amplitudes are the natural objects for the dynamics: a
symplectic flow $\Sf_t$ acts on them by the Koopman
operator~\cite{Koopman}, $\psi\mapsto\psi\circ\Sf_t^{-1}$, which is
linear and unitary. How amplitudes give
probabilities is explained in Section~\ref{sec:measured}: what is
registered is an overlap of two amplitudes, and its square is a
probability density.

For a reversible flow the two descriptions evolve consistently:
transporting the amplitude and then squaring gives the transported
density. With dissipation they do not, because the square root of a
mixture is not the mixture of the square roots. The amplitude that then
evolves linearly is the amplitude of the state \emph{relative to the thermal cell}, and the density is recovered from it as an overlap instead of a
square (Section~\ref{sec:staraction}).

\subsection{Observables and what is measured}\label{sec:measured}

Observables are functions on phase space. They commute, and they do not
change the state. But no instrument reads the value of a function at a
point. Every measurement is taken through a cell. This has three
consequences.

\paragraph{Observables are measured through a cell.}
Let the instrument have the cell $(J_a,\ea )$, with covariance
$\Sigma_a=\ea  g_{J_a}^{-1}$ and density $\rho_a$. What it registers of a
function $f$ is the smoothed function
\begin{equation}\label{eq:smooth}
F=\mathcal T_{\Sigma_a}f,\qquad F(x)=\int f\,\rho_a^{\,x}\,dq\,dp,\qquad \mathcal T_{\Sigma_a}=e^{\frac12\Sigma_a^{ab}\partial_a\partial_b} .
\end{equation}
Its value at $x$ is the mean of $f$ over the instrument cell centred at
$x$. We call this registration a \emph{measurement}, and $F$ the
measurement of $f$ through the cell $\Sigma_a$. For any covariance
$\Sigma$ we write $\mathcal T_\Sigma=e^{\frac12\Sigma^{ab}\partial_a\partial_b}$, the average over the centred Gaussian $\rho_\Sigma$ of covariance $\Sigma$, that is, the convolution with it. We write no separate sign for convolution: every convolution in this paper is such a Gaussian average. The operator is symmetric and additive, $\int(\mathcal T_\Sigma f)\,\rho=\int f\,(\mathcal T_\Sigma\rho)$ and $\mathcal T_\Sigma\mathcal T_{\Sigma'}=\mathcal T_{\Sigma+\Sigma'}$, so it acts on densities as well as on observables, and $\mathcal T_\Sigma\rho$ is the density $\rho$ blurred by the cell $\Sigma$. A measurement registers. It does
not change the state, and it is not followed here by a conditioning of the
state on the registered values. For a physicist the picture is that of a
detector of finite aperture: it responds to a neighbourhood of a point,
not to the point, and what it reports is an average over that
neighbourhood.

\paragraph{The product of measurements.}
The measurement of a product is not the product of the measurements. For
example, the instrument registers $q$ as $q$, but it registers $q^2$ as
$q^2+\Sigma_a^{qq}$: the square of the reading plus the variance of the instrument.
In general the measurements carry a new commutative product,
\begin{equation}\label{eq:abelian}
F\circ_\Sigma G:=\mathcal T_\Sigma\bigl(\mathcal T_\Sigma^{-1}F\cdot\mathcal T_\Sigma^{-1}G\bigr)
=m\bigl(e^{\Sigma^{ab}\partial_a\otimes\partial_b}(F\otimes G)\bigr),
\qquad
F\circ_\Sigma G-FG=\Sigma(dF,dG)+O(\Sigma^2),
\end{equation}
where $m$ is pointwise multiplication and the second expression is meant on
polynomials. This is the abelian deformation of
Wildberger~\cite{Wildberger}. Its meaning is statistical: $(F\circ_{\Sigma_a}G)(x)$
is the mean of $fg$ over the cell at $x$, so $F\circ_{\Sigma_a}G-FG$ is the
covariance of $f$ and $g$ in that cell. To first order it is the metric
bracket of Section~\ref{sec:phase} multiplied by the scale: for the standard
cell, $\Sigma_a(dF,dG)=\ea (F,G)$.

\paragraph{What is measured is an overlap.}
The dynamics transports the amplitude of the state. A measurement compares
the transported amplitude with the amplitude of the instrument cell placed
at $y$, as a matched filter compares a received signal with the
transmitted one \cite{AT2}. Let the state have, after transport, covariance
$\Sigma$ and centre $a$, and let the instrument cell have covariance $\Sigma_a$.
What is registered at $y$ is the overlap of the two amplitudes,
\begin{equation}\label{eq:overlap}
\bigl\langle\psi_{\Sigma_a}^{\,y},\psi_{\Sigma}^{\,a}\bigr\rangle
=\frac{\det(\Sigma_a\Sigma)^{1/4}}{\det\bigl(\tfrac12(\Sigma_a+\Sigma)\bigr)^{1/2}}\;
\exp\Bigl(-\tfrac14\,(y-a)^T(\Sigma_a+\Sigma)^{-1}(y-a)\Bigr).
\end{equation}
This extends Accardi's square-root calculus from one state, for which
$\langle\psi,f\psi\rangle=\int f\rho$, to a pair of states. Comparing the
transported state with a reference state is where a conditioning would
begin. We stop at the registration.

Squaring the overlap and normalising it in the position of the instrument gives a density. As a function of
the position $y$ of the instrument,
\begin{equation}\label{eq:overlapsquared}
\bigl\langle\psi_{\Sigma_a}^{\,y},\psi_{\Sigma}^{\,a}\bigr\rangle^2
=c\,\bigl(\mathcal T_{\Sigma_a}\rho_\Sigma^{\,a}\bigr)(y),\qquad
c=(8\pi)^N\frac{\det(\Sigma_a\Sigma)^{1/2}}{\det(\Sigma_a+\Sigma)^{1/2}} ,
\end{equation}
where $\rho_\Sigma$ denotes the centred Gaussian of covariance $\Sigma$. After
normalisation in $y$ this is the density of the registered values, and the
mean of a measurement is
\begin{equation}\label{eq:classprob}
\int F\,\rho\;dq\,dp=\int f\,\bigl(\mathcal T_{\Sigma_a}\rho\bigr)\;dq\,dp .
\end{equation}
In both readings the covariances of the state and of the instrument add:
the registered values have covariance $\Sigma_a+\Sigma$. The textbook expression
$\int f\rho$, with $f$ sharp, is the limit $\Sigma_a\to0$ of an infinitely sharp
instrument, which the cell postulate below excludes. The prefactor
of~\eqref{eq:overlap} is at most one, with equality only if $\Sigma_a=\Sigma$: a mismatch between the two cells is a loss. In this paper three objects are kept apart: the overlap~\eqref{eq:overlap} of two amplitudes, the density $\mathcal T_{\Sigma_a}\rho$ of the registered values, and the mean~\eqref{eq:classprob} of an observable.

\paragraph{The smallest cell and the noise are averages too.}
In the model of Section~\ref{sec:oncells} two more Gaussian averages
stand between the motions of the target and what the instrument meets.
The first is the smallest cell. A motion is a point of phase space. The motions of a target enter through a mixing weight $\rho^\circ$, which may be arbitrarily sharp and is not a state: no description of the target is sharper than a smallest cell (Section~\ref{sec:postulate}). The target is the mixture of smallest cells with that weight, $\mathcal T_{\lambda_0g_b^{-1}}\rho^\circ$. The second
is the background noise, which adds to each registered value an
independent Gaussian error of covariance $\nu g_b^{-1}$. So the
instrument meets the state
\begin{equation}\label{eq:state}
\rho=\mathcal T_{\Sb}\,\rho^\circ ,
\qquad \Sb=(\lambda_0+\nu)\,g_b^{-1},
\end{equation}
and the registered values have covariance $\Sigma_a+\Sb+\Sigma^\circ$.
All these averages are passive: none acts on the motions. They differ in
their role in the budget. The instrument cell fixes what a registration
can resolve, and so the account $M$. The cell $\Sb$ is the thermal cell:
the state of a target at rest, and the reference for the excess.

\paragraph{Transport algebras.}
We write star products in the notation of Yoshioka~\cite{Yoshioka}. For
a complex symmetric matrix $K$ and a deformation parameter $\lambda>0$,
\begin{equation}\label{eq:yoshioka}
f\star_{\lambda,K}g=f\,\exp\Bigl(\frac{i\lambda}{2}\,
\overleftarrow{\partial_x}\,(P+K)\,\overrightarrow{\partial_x}\Bigr)\,g ,
\end{equation}
where $\overleftarrow{\partial_x}$ acts on $f$ and
$\overrightarrow{\partial_x}$ on $g$. Every $\star_{\lambda,K}$ is associative on
polynomials, its commutator is $[f,g]_{\star_{\lambda,K}}=i\lambda\{f,g\}+O(\lambda^2)$,
and $[q_j,p_k]_{\star_{\lambda,K}}=i\lambda\,\delta_{jk}$. (Yoshioka writes the
antisymmetric part as $J$ in the variables $(u,v)=(p,q)$; with
$w=(q,p)$ it is our $P$.) The case $K=0$ is the Moyal product. Two
products of the family are isomorphic through Yoshioka's
\emph{intertwiner}
\begin{equation}\label{eq:intertwiner}
I_{K_1}^{K_2}=\exp\Bigl(\frac{i\lambda}{4}\,\partial_x(K_2-K_1)\partial_x\Bigr),
\qquad
I_{K_1}^{K_2}\bigl(f\star_{\lambda,K_1}g\bigr)=I_{K_1}^{K_2}f\star_{\lambda,K_2}I_{K_1}^{K_2}g .
\end{equation}
Comparing with~\eqref{eq:smooth}, an intertwiner from the Moyal product is
a measurement:
\begin{equation}\label{eq:intertwinermeasurement}
I_0^{K}=\mathcal T_\Sigma\qquad\text{with}\qquad \Sigma=\frac{i\lambda}{2}\,K .
\end{equation}
It is a positive smoothing exactly when $iK$ is a real positive matrix.
The star product of a cell $(J,\lambda)$ \cite{Cells} is the member
\[
\star_{\lambda,K}\quad\text{with}\quad K=-i\,g_J^{-1},
\]
whose intertwiner from the Moyal product is the measurement through the cell of covariance $\tfrac\lambda2g_J^{-1}$. Its deformation parameter is the scale of the cell, as in \cite{Cells}, and the cell is its idempotent. The first subscript of a star product is always its deformation parameter; when the shape is fixed we write $\star_\lambda$ for the product of the cell of scale $\lambda$. So $\lambda$ is at once the size of the cell and the deformation parameter of its product, and the cell is the idempotent of that product \cite{Cells}.

In this paper a star product is used only as a \emph{transport algebra}.
It acts on states: its star exponential is a propagator that carries a
state forward in time (Section~\ref{sec:staraction}). Observables do
not use it. They are functions, they multiply pointwise, and they are
measured through cells with the commutative product~\eqref{eq:abelian}.
Deformation quantization turns the transport algebra into the algebra of
observables. We do not take that step, and everything here remains
classical: the overlap of two positive amplitudes is an ordinary integral.

\subsection{The cell postulate and the entropy}\label{sec:postulate}

We postulate a smallest scale: no state is sharper than a smallest cell
of scale $\lambda_0$. With $P=\omega^{-1}$ the Poisson tensor,
\begin{equation}\label{eq:postulate}
\Sigma+i\lambda_0P\ \ge\ 0\quad\Longleftrightarrow\quad
\sigma_j(\Sigma)\ \ge\ \lambda_0\qquad (j=1,\dots,N).
\end{equation}
This has the form of the Robertson--Schr\"odinger inequality. In words: no state may be concentrated in a region of phase space smaller than a smallest cell. This is the central axiom of the paper. The scale $\lambda_0$ is universal, the same for all states and instruments. It has a geometric meaning. Phase space is a coadjoint orbit of the Heisenberg group, and the cell of a star product of scale $\lambda_0$ is the Gaussian $\tfrac{\lambda_0}2g_J^{-1}$ of positive type on that group, smoothed by itself \cite{Spherical}. A covariance satisfies~\eqref{eq:postulate} if and only if it is of this form: $\Sigma=\Sigma'+\tfrac{\lambda_0}2g_J^{-1}$ for some shape $J$ and some $\Sigma'$ with $\Sigma'+\tfrac{i\lambda_0}2P\ge0$. So the smallest cells are the cells of the transport algebras of the smallest admissible scale, and they attain the bound in every symplectic plane. Positivity of this type survives multiplication by any ordinary characteristic function, so the admissible set is closed under Gaussian averaging: if $\Sigma$ satisfies~\eqref{eq:postulate}, so does $\Sigma+V$ for every $V\ge0$. The postulate is here a classical axiom, imposed on the covariances of ordinary probability
densities, and $\lambda_0$ is a classical scale, not Planck's constant \cite{Cells}, although it plays the role that Planck's constant plays in quantum theory \cite{PaperII}. For a balanced cell it reads $\lambda\ge\lambda_0$. The postulate is imposed on every probability description: on the
target as on the state~\eqref{eq:state}. A single motion, like a point,
is not a state. In the model the target $\Sigma^\circ+\lambda_0g_b^{-1}$
and the state $\Sigma^\circ+\Sb$ are admissible by construction, because
the admissible set is closed under Gaussian averaging.
The entropy of a Gaussian depends only on its symplectic eigenvalues.
Counting phase space in smallest cells, so that the smallest cell has
entropy zero, gives
\begin{equation}\label{eq:entropy}
S=\frac k2\log\det\frac{\Sigma}{\lambda_0}
=k\sum_{j=1}^N\log\frac{\sigma_j}{\lambda_0},\qquad
S_{\mathrm{balanced}}=Nk\log\frac{\lambda}{\lambda_0} .
\end{equation}
The entropy vanishes at $\lambda=\lambda_0$, where everything is known up to one cell. It is a renormalised \emph{cell entropy}: the differential entropy $h(\rho)=-\int\rho\log\rho$ of the same Gaussian is $h=S/k+N\log(2\pi e\lambda_0)$, so the two differ by a constant fixed by $\lambda_0$.

In quantum theory the inequality~\eqref{eq:postulate} is a theorem, with
$\hbar/2$ in the place of $\lambda_0$. Here it is an assumption about
classical states, and no quantum formula is used.

\section{Fixed scale: cells move on coadjoint orbits}
\label{sec:fixed}

This section answers the first question of Section~\ref{sec:thispaper}:
which motions preserve the scale and the entropy? The answer is: all
reversible linear motions. They change the shape of a cell and never its
size. This is Liouville's theorem, in the form that it takes for Gaussian
states: a Hamiltonian flow preserves phase-space volume, and for a
Gaussian the entropy is the logarithm of the volume of its cell.

A real quadratic Hamiltonian is $H(x)=\tfrac12x^TQx$, with $Q$ a symmetric
matrix. Its flow is linear,
\begin{equation}\label{eq:linear}
\dot x=Lx,\qquad L=PQ ,
\end{equation}
and the matrices $L$ obtained in this way form the Lie algebra $\spR$ of
the linear canonical group $Sp(2N,\R)$.

\begin{proposition}\label{prop:orbit}
Let $H_1$ be a real quadratic Hamiltonian, $L\in\spR$ the matrix of its
flow~\eqref{eq:linear}, and $\Sf_t=e^{tL}$. Then
\begin{equation}\label{eq:transport}
\dot\Sigma=L\Sigma+\Sigma L^T,\qquad \Sigma_t=\Sf_t\Sigma_0\Sf_t^T,\qquad
J_t=\Sf_tJ_0\Sf_t^{-1},
\end{equation}
the symplectic eigenvalues of $\Sigma_t$ are constant, and so is the entropy.
A balanced cell remains balanced with the same scale $\lambda$.
\end{proposition}

\begin{proof}
The transport law is the push-forward of second moments by a linear map.
Symplectic congruence preserves the Williamson spectrum,
and~\eqref{eq:entropy} depends on it alone.
\end{proof}

\paragraph{The orbit.}
The set of all covariances that can be reached from a given one by linear
canonical transformations is called its \emph{coadjoint orbit}. The name
comes from the following fact. Pair a symmetric tensor $\Sigma$ with a
quadratic Hamiltonian $H(x)=\tfrac12x^TQx$ by
$\langle\Sigma,Q\rangle=\tfrac12\tr(\Sigma Q)$. Then the symmetric tensors
are the dual of $\spR$, and the map
\[
\mu(x)=xx^T,\qquad \langle\mu(x),Q\rangle=H(x),
\]
is the moment map of the linear symplectic action. The covariance of a
centred density is the mean of the moment map,
\begin{equation}\label{eq:meanmoment}
\Sigma=\int\mu(x)\,\rho(x)\,dq\,dp ,
\end{equation}
and~\eqref{eq:transport} is coadjoint motion \cite{GS}. The orbit through a
balanced cell is the Siegel space at scale $\lambda$. Under the pairing above, congruence $\Sigma\mapsto A\Sigma A^T$ is the coadjoint action. Functions that are constant on every orbit are called Casimir functions. The symplectic eigenvalues are Casimir functions. On balanced cells all of them equal $\lambda$, so there the entropy is a Casimir function and labels the orbits: no real quadratic Hamiltonian can change it.

\paragraph{In the example.}
For $N=1$ the covariances form a three-dimensional space, and the orbits
are the sheets $x_0^2-x_1^2-x_2^2=\lambda^2$ of hyperboloids, one sheet for
each value of the entropy. In Figure~\ref{fig:orbits} each sheet is drawn
as a horizontal line. For $N\ge2$ a level set of the entropy among all
covariances contains many orbits, most of them unbalanced. Among balanced
cells it is a single orbit, and that is the only sense in which this paper
speaks of surfaces of constant entropy.

\paragraph{A caution on the word orbit.}
The orbit of this paper is not the trajectory of a point of phase space.
A trajectory belongs to one Hamiltonian, and along it the energy is
conserved. A coadjoint orbit belongs to all quadratic Hamiltonians at
once, and what is conserved on it is the entropy. A single point $x$ has
the covariance $\mu(x)=xx^T$, which lies on the degenerate orbit where
every symplectic eigenvalue vanishes. Averaging over a density moves the
state to a regular orbit, and the cell postulate keeps it at least
$\lambda_0$ away from the degenerate one.

\paragraph{Two kinds of reversible motion.}
Fix a cell of shape $J$. Every $L\in\spR$ splits uniquely as
\[
L=L_{\mathrm r}+L_{\mathrm s},\qquad
L_{\mathrm r}=\tfrac12\bigl(L-JLJ\bigr),\quad
L_{\mathrm s}=\tfrac12\bigl(L+JLJ\bigr),
\]
where $L_{\mathrm r}$ commutes with $J$ and $L_{\mathrm s}$ anticommutes
with it.
\begin{itemize}
\item The part $L_{\mathrm r}$ is a \emph{rotation}. Its flow preserves $J$:
it moves points inside the cell and leaves the cell fixed: its flow $\Sf_t$ satisfies $\Sf_t^Tg_J\Sf_t=g_J$, so $\Sf_t\Sigma\Sf_t^T=\Sigma$. These form a
copy of $\fu(N)$.
\item The part $L_{\mathrm s}$ is a \emph{squeeze}. Its flow changes the
shape and orientation of the cell.
\end{itemize}
For one oscillator and the circular cell, the rotations are generated by
$\varphi$, and the squeezes by $qp$ and $\tfrac12(q^2-p^2)$. Neither kind
changes the scale. Nothing in $\spR$ can leave the orbit.

\paragraph{Generic Hamiltonians.}
Nothing in this section uses the Hamiltonian $H_b$ of the model. The
statements hold for every real quadratic Hamiltonian, elliptic, parabolic
or hyperbolic: an oscillator, a free particle, an inverted oscillator. The
restriction to $H_b$ begins with the thermal cell
(Section~\ref{sec:kmscell}), because only a positive Hamiltonian has a
Gibbs state, and only one with a single frequency has a balanced one.

\section{Changing the scale: dilations and temperature}
\label{sec:conformal}

This section answers the second question: which motions change the scale?
It has two parts. Section~\ref{sec:dilation} shows that the simplest such
motion is a dilation, and that a damped oscillator is a Hamiltonian
motion plus a dilation. Sections~\ref{sec:lich} and~\ref{sec:kmscell} show
what a temperature is in the language of cells: the equilibrium state at
temperature $T$ is a cell of scale $kT/\Omega$. So changing the scale of a
cell and changing its temperature are the same kind of motion: a dilation carries a thermal cell to a thermal cell of another temperature.

The word ``conformal'' appears in both parts with two different meanings.
A dilation is a \emph{conformally symplectic flow}: it multiplies the
symplectic form by a constant. Lichnerowicz's \emph{conformal bracket}
multiplies the Poisson tensor by a function. The two meet at the end of
the section.

\subsection{The dilation}\label{sec:dilation}

Let $\Eu=\sum_j(q_j\partial_{q_j}+p_j\partial_{p_j})$ be the Euler field.
The flow of $-\gamma\Eu$, $\gamma>0$, is the uniform contraction
$\delta_t(x)=e^{-\gamma t}x$. It is not symplectic. It is \emph{conformally
symplectic}: it multiplies the symplectic form by a constant,
\begin{equation}\label{eq:dilation}
\delta_t^{*}\omega=e^{-2\gamma t}\omega,\qquad
\mathcal L_{-\gamma\Eu}\,\omega=-2\gamma\,\omega .
\end{equation}
A covariance is carried to one of the same shape and a smaller scale:
\begin{equation}\label{eq:dilationcell}
\Sigma(t)=e^{-2\gamma t}\Sigma(0),\qquad
\lambda(t)=e^{-2\gamma t}\lambda(0),\qquad J(t)=J(0).
\end{equation}
The ellipsoid shrinks without changing shape. If it were a cell, its entropy would by~\eqref{eq:entropy} fall at a constant rate,
\begin{equation}\label{eq:Sdot}
\dot S=Nk\,\frac{\dot\lambda}{\lambda}=-2\gamma Nk .
\end{equation}
The dilation commutes with every real quadratic Hamiltonian. It is the
smallest step outside Hamiltonian mechanics, and it is exactly the step
that crosses the orbits. The damped oscillator is made of these two pieces. In the model the dilation acts on the motions of the target and not on its states: a state contains the smallest cell and the noise, which the dilation does not contract (Section~\ref{sec:time}).

\begin{proposition}[The damped oscillator]\label{prop:damped}
Let $H=\tfrac12p^2+\tfrac12\Omega_0^2q^2$ (unit mass) and consider
$\dot q=p$, $\dot p=-\Omega_0^2q-2\gamma p$, with $\gamma<\Omega_0$. Its
vector field is
\begin{equation}\label{eq:damped}
X_H-2\gamma\,p\,\partial_p=X_{H_0}-\gamma\Eu,\qquad
H_0=H+\gamma\,qp=\tfrac12(p+\gamma q)^2+\tfrac12\Omega^2q^2,\qquad
\Omega^2=\Omega_0^2-\gamma^2 ,
\end{equation}
where $X_H$ denotes the Hamiltonian vector field of $H$.
\end{proposition}

\begin{proof}
$X_{\gamma qp}=\gamma(q\partial_q-p\partial_p)$, so
$X_H-2\gamma p\partial_p=X_{H+\gamma qp}-\gamma(q\partial_q+p\partial_p)$;
completing the square gives $H_0$.
\end{proof}

So the simplest dissipative system of mechanics is a real quadratic
Hamiltonian, which moves a covariance along its orbit, plus a dilation, which moves it across. Two details matter later. The friction acts on $p$ alone,
but the splitting does not respect this: the Hamiltonian part absorbs the
squeeze $\gamma qp$, which shifts the frequency from $\Omega_0$ to
$\Omega$. And the cell that the new Hamiltonian $H_0$ preserves is not the
circle of the undamped oscillator. It is a slightly tilted ellipse, and it
will be the shape $J_b$ of the thermal cell. (For the damped oscillator in deformation quantization see \cite{Dito,BW} and Section~\ref{sec:time}.)

\subsection{The inverse temperature as a conformal factor}\label{sec:lich}

On the functions on phase space consider, instead of the pointwise product
$uv$, the product $u\cdot_f v=f\,uv$, where $f$ is a fixed positive
function. Lichnerowicz showed that the brackets compatible with this
rescaled product are brackets of the form \cite{Lich}
\begin{equation}\label{eq:jacobi}
[u,v]_f=f\,\{u,v\}+u\,\{f,v\}-v\,\{f,u\} .
\end{equation}
The first term is the Poisson bracket with its tensor multiplied by $f$:
this is the sense in which the structure is conformal. For $f=1$ the
bracket is the Poisson bracket. In statistical mechanics the conformal
factor is fixed by the Hamiltonian and by the inverse temperature
$\beta=1/kT$:
\begin{equation}\label{eq:fbeta}
f_\beta=e^{-\beta H/2}.
\end{equation}
Recall that a state with density $\rho$ satisfies the classical
Kubo--Martin--Schwinger (KMS) condition at inverse temperature $\beta$
\cite{AGGL} if
$\langle\{a,b\}\rangle=\beta\,\langle b\,\{a,H\}\rangle$ for all observables
$a,b$. This condition characterises equilibrium without mentioning the
Gibbs formula. Its origin is one integration by parts. For the Gibbs
density $\rho=e^{-\beta H}/Z$ one has $\{a,\rho\}=-\beta\rho\,\{a,H\}$.
Since the integral of a Poisson bracket vanishes, $\int\{a,\rho\,b\}=0$,
that is,
\[
\int\rho\,\{a,b\}=-\int b\,\{a,\rho\}=\beta\int\rho\,b\,\{a,H\}.
\]
The condition keeps this
identity and forgets the formula for $\rho$. Its advantage is that it does
not need the normalisation $Z$, and so it still makes sense for infinite
systems, where $Z$ does not exist.

\begin{theorem}[Lichnerowicz \cite{Lich,BFLS}]\label{thm:lich}
Let $\rho$ be a smooth positive probability density on $\R^{2N}$ and $\langle\,\cdot\,\rangle$ its expectation, and let the observables be smooth functions of polynomial growth for which all the integrals below converge. The following are equivalent:
\begin{enumerate}
\item[(i)] $\rho$ satisfies the classical KMS condition at inverse
temperature $\beta$;
\item[(ii)] for all observables $a,b$,
\begin{equation}\label{eq:kms}
\bigl\langle e^{\beta H/2}\,[a,b]_{f_\beta}\bigr\rangle=0 ;
\end{equation}
\item[(iii)] $\rho=f_\beta^{2}/Z$: the amplitude of the state is the
conformal factor, $\sqrt{\rho}=f_\beta/\sqrt Z$.
\end{enumerate}
\end{theorem}

\begin{proof}
From~\eqref{eq:jacobi} and~\eqref{eq:fbeta},
\begin{equation}\label{eq:expanded}
e^{\beta H/2}\,[a,b]_{f_\beta}
=\{a,b\}-\tfrac{\beta}{2}\bigl(a\,\{H,b\}-b\,\{H,a\}\bigr).
\end{equation}
Integrate against $\rho$ and move the brackets off $a$ by parts, using
$\int\{u,v\}\,dq\,dp=0$. Condition~\eqref{eq:kms} for all $a$ becomes
\[
\{\rho,b\}+\beta\rho\,\{H,b\}+\tfrac{\beta}{2}\,b\,\{H,\rho\}=0
\qquad\text{for all } b .
\]
Taking $b=1$ gives $\{H,\rho\}=0$, and then
$\{\log\rho+\beta H,\,b\}=0$ for all $b$, so $\log\rho+\beta H$ is constant:
(ii)$\Leftrightarrow$(iii). The same integration by parts applied to the
KMS condition gives $\{\log\rho+\beta H,a\}=0$ for all $a$:
(i)$\Leftrightarrow$(iii).
\end{proof}

Statement (iii) is the form we use: the function by which Lichnerowicz
rescales the Poisson tensor is, up to normalisation, the amplitude of the
equilibrium state. The next subsection shows that for a quadratic
Hamiltonian this amplitude is the amplitude of a cell.

\subsection{The conformal factor is the cell amplitude}\label{sec:kmscell}

\begin{proposition}\label{prop:kms}
Let $H=\Omega\varphi$ on $\R^{2N}$, and let $J$ be the standard shape,
for which $g_J(x,x)=2\varphi$. Then:
\begin{enumerate}
\item[(i)] the Gibbs density of $H$ is the density of a balanced cell,
$\rho_\beta=\rho_{J,\lambda}$, with scale
\begin{equation}\label{eq:thermal}
\lambda=\frac{1}{\beta\Omega}=\frac{kT}{\Omega};
\end{equation}
\item[(ii)] the conformal factor is the amplitude of that cell,
$f_\beta=(2\pi\lambda)^{N/2}\,\psi_{J,\lambda}$;
\item[(iii)] among the cells $(J,\lambda')$, condition~\eqref{eq:kms} holds
only for $\lambda'=\lambda$.
\end{enumerate}
\end{proposition}

\begin{proof}
(i) $e^{-\beta H}=e^{-\beta\Omega\varphi}$, and by~\eqref{eq:stddensity} the
density of the cell of scale $\lambda$ is proportional to
$e^{-\varphi/\lambda}$; the two agree when $1/\lambda=\beta\Omega$.
(ii) $f_\beta=e^{-\beta\Omega\varphi/2}=e^{-\varphi/2\lambda}$, which
is~\eqref{eq:cellamplitude} without its normalisation.
(iii) It suffices to test~\eqref{eq:kms} on $a=q_j$, $b=p_j$. Since
$\{H,p_j\}=\Omega q_j$ and $\{H,q_j\}=-\Omega p_j$, \eqref{eq:expanded}
gives
$e^{\beta H/2}\,[q_j,p_j]_{f_\beta}
=1-\tfrac{\beta\Omega}{2}(q_j^2+p_j^2)$,
whose mean in the cell $(J,\lambda')$ is $1-\beta\Omega\lambda'$
by~\eqref{eq:stddensity}.
\end{proof}
For the quadratic systems considered here, temperature is represented by
the scale~\eqref{eq:thermal} of the thermal cell. The same statement holds
for any compatible complex structure $J$: the Gibbs state of
$H=\tfrac{\Omega}{2}g_J(x,x)$ is the cell $(J,kT/\Omega)$, which we call
the \emph{thermal cell}. Part~(iii) is the equipartition identity
$\langle H\rangle=N\Omega\lambda=NkT$. Thus, within this quadratic
setting, changing the temperature amounts to moving between the coadjoint
orbits labelled by the cell scale. In this sense, a hotter oscillator is
represented by a larger cell. The two notions of
``conformal'' now meet:
\begin{center}
\renewcommand{\arraystretch}{1.2}
\begin{tabular}{@{}ll@{}}
\toprule
Lichnerowicz & covariance cell\\
\midrule
Hamiltonian $H=\tfrac{\Omega}{2}g_J(x,x)$ & shape $J$\\
inverse temperature $\beta$ & inverse scale, $\beta\Omega=1/\lambda$\\
conformal factor $f_\beta=e^{-\beta H/2}$ & amplitude $\psi_{J,\lambda}$ of
the cell\\
Gibbs density $f_\beta^{2}/Z$ & density $\rho_{J,\lambda}$ of the cell\\
change of $\beta$ & motion across the orbits\\
\bottomrule
\end{tabular}
\end{center}
In particular a dilation~\eqref{eq:dilationcell} carries one thermal cell to another, with $\beta(t)=e^{2\gamma t}\beta(0)$. This is a statement about the family of thermal cells. In the model the temperature $\Tb$ is fixed, and the dilation acts on the motions.

\paragraph{Domain of temperatures.}
The thermal cell~\eqref{eq:thermal} satisfies the cell
postulate~\eqref{eq:postulate} if and only if
\begin{equation}\label{eq:T0}
T\ \ge\ T_0:=\frac{\Omega\lambda_0}{k}.
\end{equation}
Within the classical model, this lower bound is imposed
by the cell postulate. It is not asserted as a universal lower bound on
temperature: it states only that, in the present model, a thermal cell
below $T_0$ would have scale smaller than the prescribed smallest scale $\lambda_0$. All thermal statements of this paper are made for $T\ge T_0$. In the model $\Tb=T_0+\Omega\nu/k$, so the bound holds by construction, and it is attained without noise.

\section{The information budget on covariance cells}\label{sec:budget}

In the introduction (Section~\ref{sec:oncells}) the four terms of the
budget, the capacity $C$, the two kinds of known information $M$ and
$\Phi$, and the entropy $S$, were written down for a cell without proof.
This section proves those formulas in one theorem and gives them their
geometric meaning: the entropy and the known information are distances
across the orbits, and they are orthogonal to everything that moves along
them. The set-up
supplies a reference scale $\lref$, for instance from the range over which values can be registered, or equivalently from an energy ceiling $E_{\max}=N\Omega\lref$. Following Appendix~\ref{app:manukian}, the
capacity is the entropy that the system has when nothing is known beyond
the set-up: the entropy of the reference cell. The thermal cell is $(J_b,\lb)$, with $\Tb=\Omega\lb/k$ and Hamiltonian
$H_b=\tfrac{\Omega}{2}g_b(x,x)$, where $g_b=g_{J_b}$ and
$\lambda_0\le\lb\le\lref$ (and $\lb\le\ea $ when values are
registered through an instrument of scale $\ea $).

\begin{theorem}[Orbit form of the information budget]\label{thm:budget}
For a balanced cell $(J,\lambda)$ with $\lambda_0\le\lambda\le\lref$:
\begin{enumerate}
\item[(i)] \emph{Additivity across orbits.}
\begin{equation}\label{eq:CS}
C=Nk\log\frac{\lref}{\lambda_0},\qquad S=Nk\log\frac{\lambda}{\lambda_0},
\qquad M+\Phi=C-S=Nk\log\frac{\lref}{\lambda}.
\end{equation}
The entropy and the known information are functions of the orbit of the
cell alone, and the known information does not depend on $\lambda_0$. If values are registered through an instrument of scale
$\ea $, with $\lambda\le\ea \le\lref$, the known information
splits as
\begin{equation}\label{eq:MPhicells}
M=Nk\log\frac{\lref}{\ea },\qquad \Phi=Nk\log\frac{\ea }{\lambda}.
\end{equation}
\item[(ii)] \emph{The physics account at equilibrium.} For the thermal cell,
with no registration ($M=0$),
\begin{equation}\label{eq:Phieq}
\Phieq=Nk\log\frac{\lref}{\lb} .
\end{equation}
After a registration, $\lref$ is replaced by $\ea $:
$\Phieq=Nk\log(\ea /\lb)$.
\item[(iii)] \emph{The excess.} The relative entropy of the cell with
respect to the thermal cell, $\Phiex:=k\,D(\rho_{J,\lambda}\,\|\,\rho_{J_b,\lb})$,
is
\begin{equation}\label{eq:Phiex}
\frac{\Phiex}{k}=\frac{\lambda}{2\lb}\tr\bigl(g_b\,g_J^{-1}\bigr)-N
-N\log\frac{\lambda}{\lb}\ \ge\ 0 ,
\end{equation}
with equality only at the thermal cell. It is the free energy above
equilibrium: with $E=\langle H_b\rangle$ and $\mathcal F=E-\Tb S$,
\begin{equation}\label{eq:free}
\Tb\,\Phiex=\mathcal F-\mathcal F_b .
\end{equation}
We call $\mathcal F$ the \emph{free energy}, by its form. As the target damps it can only decrease, and its minimum is the thermal cell.
\end{enumerate}
\end{theorem}

\begin{proof}
(i) is~\eqref{eq:entropy} for the cell and for the reference cell.
(ii) is (i) at $\lambda=\lb$.
(iii) The relative entropy of two centred Gaussians of covariances $\Sigma$
and $\Sigma_b$ is
$\tfrac12[\tr(\Sigma_b^{-1}\Sigma)-2N-\log\det(\Sigma_b^{-1}\Sigma)]$, which
gives~\eqref{eq:Phiex}. The matrix $g_b\,g_J^{-1}$ is conjugate to a
positive symplectic matrix, whose eigenvalues come in pairs $\mu,1/\mu$; so
$\tr(g_b g_J^{-1})\ge2N$ with equality only for $J=J_b$, and
$x-1-\log x\ge0$ gives the inequality. Finally
$E=\tfrac{\Omega\lambda}{2}\tr(g_bg_J^{-1})$, $E_b=N\Omega\lb$ and
$\Tb=\Omega\lb/k$ give~\eqref{eq:free}.
\end{proof}

\paragraph{Reading.}
The budget is read on the vertical axis of Figure~\ref{fig:orbits}. What is
known is how far the orbit of the cell lies below the reference orbit.
What is unknown is how far it lies above the smallest cells. The capacity
is fixed by the set-up.

The excess~\eqref{eq:Phiex} has two sources, one for each coordinate of the
cell. The first is the wrong size: $N[\lambda/\lb-1-\log(\lambda/\lb)]$
when $J=J_b$. The second is the wrong shape, through $\tr(g_bg_J^{-1})$.
The second is information stored in the shape of the cell, relative to the thermal cell, and the flow of $H_b$ does not remove it.

\paragraph{States of the model.}
The theorem holds for every balanced cell in the range. The states of the
model are those of the form $\Sigma=\Sigma^\circ+\Sb$, with
$\Sigma^\circ\ge0$ the covariance of the motions. For them
$\tr(g_b\Sigma)=\tr(g_b\Sigma^\circ)+2N\lb$, so
\[
E-E_b=\tfrac\Omega2\,\tr\bigl(g_b\Sigma^\circ\bigr)
\]
is the mean energy of the motions, that is, the energy of the target
above its energy at rest, and $S\ge S_b$. A state need not be centred. If
the motions have the mean $a$, so has the state. Its entropy is unchanged,
and
\begin{equation}\label{eq:displaced}
\frac{\Phiex}{k}\ \longmapsto\ \frac{\Phiex}{k}+\frac{g_b(a,a)}{2\lb},
\qquad
E\ \longmapsto\ E+\tfrac\Omega2\,g_b(a,a),
\end{equation}
so~\eqref{eq:free} holds as it stands. For the sharpest target, a
smallest cell centred at $a$, $\Sigma^\circ=0$: the state is the thermal
cell centred at $a$, $S=S_b$, and the whole excess is the energy of the
displacement divided by the temperature of the thermal cell,
\begin{equation}\label{eq:snr}
\Phiex=k\,\frac{g_b(a,a)}{2\lb}=\frac{E-E_b}{\Tb} .
\end{equation}

The knowledge in~\eqref{eq:snr} is knowledge of where the target is. The
budget books it under the physics, as excess, and not under the
registration: $M$ is fixed by the instrument alone and does not depend on
the state. This follows the convention of Remark~\ref{rem:convention}.
Whether a position should count as registered is a question of
conditioning, which is not treated.

\paragraph{The energy term.}
Writing~\eqref{eq:free} as $\Phiex=S_b-S+(E-E_b)/\Tb$ and using
$\Phieq=C-M-S_b$ gives
\begin{equation}\label{eq:heatterm}
\Phi=C-M-S=\Phieq+\Phiex-\frac{E-E_b}{\Tb}.
\end{equation}
So the split $\Phi=\Phieq+\Phiex$ of the finite case holds exactly when the
cell has the energy of the thermal cell, which is the equal-energy condition of
Section~\ref{sec:finite}. Otherwise the two differ by $(E-E_b)/\Tb$; for a state of the model this is the energy of the target above rest, divided by $\Tb$.

\paragraph{The entropy as a function on phase space.}
The accounts of Theorem~\ref{thm:budget} are numbers attached to a state.
Each is the mean of a function on phase space, and these functions show the
variation of the probabilities that the Boltzmann factor produces. The
\emph{local entropy} of a cell at the point $x$ is
\begin{equation}\label{eq:localS}
\mathcal S(x)=-k\log\bigl[(2\pi e\lambda_0)^N\rho_{J,\lambda}(x)\bigr]
=S+k\Bigl(\frac{g_J(x,x)}{2\lambda}-N\Bigr),
\end{equation}
the information that the location $x$ would carry if it were revealed:
small where the state is concentrated, large where it is thin. Its mean is
$S$, by~\eqref{eq:stddensity}. For the thermal cell
$g_b(x,x)/2\lb=H_b(x)/k\Tb$, and the local entropy is the entropy $S_b$ corrected by the energy,
\begin{equation}\label{eq:localSb}
\mathcal S_b(x)=S_b+\frac{H_b(x)-E_b}{\Tb}.
\end{equation}
A point of low energy is probable and carries less than $S_b$; a point of
high energy is rare and carries more. At the centre of the cell the deficit
is $Nk$. Since $H_b/k\Tb$ has the Gamma law of shape $N$, the local entropy
fluctuates about its mean with standard deviation $k\sqrt N$: in the
guiding example, one oscillator with $S_b=6$ bits, the spread is
$1/\log2\approx1.44$ bits; for $N=64$ modes it is about $11.5$ bits.

The same holds for the known information. With $\mathcal S$ in the place
of $S$, the budget defines a local known information
$C-M-\mathcal S(x)$; for the thermal cell it equals
$\Phieq-(H_b(x)-E_b)/\Tb$. The knowledge supplied by the physics is
largest at the bottom of the energy and becomes negative far out, where the
Boltzmann factor makes a point less probable than the instrument cell
alone would. Only its mean, $\Phieq$, has a sign. This is the continuous
form of $k\log(\mathcal N_ap_i)$ in~\eqref{eq:finitePhi}.

The count of cells of Section~\ref{sec:oncells} treats every cell alike. It
is recovered on the shell of typical energies: since the relative
fluctuation of $H_b$ is $1/\sqrt N$, for large $N$ the thermal cell is
concentrated near the energy surface $H_b=E_b$, where
$\mathcal S_b=S_b$, and the number of cells of volume
$(2\pi e\lambda_0)^N$ needed to cover that shell is $e^{S_b/k}$ to leading
order in $N$ (the asymptotic equipartition property \cite{CoverThomas}).
On the shell the Shannon entropy is a Boltzmann count, as for the uniform
distribution in Section~\ref{sec:finite}; across the whole of phase space
it is the mean of~\eqref{eq:localSb}.

\begin{proposition}[Knowledge and ignorance are orthogonal]
\label{prop:orthogonal}
On balanced cells with centre $a$, shape $J$ and scale $\lambda$, the
Fisher metric is
\begin{equation}\label{eq:fisherbudget}
ds^2=\frac1\lambda\,g_J(da,da)+\tfrac12\tr\bigl((g_J\,dg_J^{-1})^2\bigr)
+N\Bigl(\frac{d\lambda}{\lambda}\Bigr)^2 .
\end{equation}
The scale direction is orthogonal to the orbits, and the entropy, which is
constant along them, has its gradient along it. The Fisher distance from a cell to a set of cells is the infimum of the distances to its members. The Fisher distance from a cell of scale $\lambda$ to the set of all balanced cells of scale $\lambda'$ is
$\sqrt N\,|\log(\lambda/\lambda')|$, attained by changing the scale alone.
Hence
\begin{equation}\label{eq:fisherdist}
S=k\sqrt N\,d_F\bigl(\text{cell},\ \text{cells of scale }\lambda_0\bigr),
\qquad
M+\Phi=k\sqrt N\,d_F\bigl(\text{cell},\ \text{cells of scale }\lref\bigr).
\end{equation}
\end{proposition}

The Fisher metric measures how well two neighbouring states can be told
apart by sampling \cite{AN}. The proposition says that changing the size
of a cell and changing its shape or position are orthogonal directions, and that the two halves of the budget are distances along the
first.

\begin{proof}
For Gaussians of mean $a$ and covariance $\Sigma$ the Fisher metric is
\[
da^T\Sigma^{-1}da+\tfrac12\tr\bigl((\Sigma^{-1}d\Sigma)^2\bigr).
\]
With $\Sigma=\lambda g_J^{-1}$ we have $\Sigma^{-1}=g_J/\lambda$ and
\[
\Sigma^{-1}d\Sigma=\frac{d\lambda}{\lambda}\,\mathbf 1+g_J\,dg_J^{-1}.
\]
The
cross term is proportional to $\tr(g_J\,dg_J^{-1})=-d\log\det g_J=0$,
because $g_J$ is symplectic, which gives~\eqref{eq:fisherbudget}. Every
term is non-negative, so the length of a path from scale $\lambda$ to scale
$\lambda'$ is at least $\sqrt N\,|\log(\lambda/\lambda')|$, with equality
for the path that changes $\lambda$ alone. Then~\eqref{eq:fisherdist}
follows from~\eqref{eq:CS}.
\end{proof}

\begin{remark}[What is and is not geometric]\label{rem:convention}
The line between knowledge and ignorance is geometric. The entropy is
constant along the orbits, and $S$ and $M+\Phi$ are proportional to the two Fisher distances along their normal. Both are non-negative: $M+\Phi\ge0$ because
$\lambda\le\lref$, and $S\ge0$ by the cell postulate.

The line between $M$ and $\Phi$ inside the known part is not given by the
cell alone. A cell shows how much is known, not where the knowledge came
from. In this paper the line is drawn by the set-up: a registration
replaces the reference cell by the instrument cell, and
$M=Nk\log(\lref/\ea )$ is the entropy removed by that replacement
(Section~\ref{sec:oncells}). This is a convention about what a
registration does. It treats the registration as a constraint on the
admissible cells, as Section~\ref{sec:finite} treats it as a constraint on
the admissible states, and it says nothing about how a particular state
is updated, which would be a conditioning.

Manukian's law for the capacity, $\Delta C\ge0$, holds here with equality.
The set-up fixes the reference orbit, and nothing in the dynamics of this
paper changes it. Its content concerns processes that change the set-up, a
volume that grows or degrees of freedom that are created, and these are
not modelled.
\end{remark}

\section{Dissipative covariance dynamics}
\label{sec:complex}

This section answers the third question. It uses only densities and covariances, and it is enough to follow the budget.
\begin{enumerate}
\item A Hamiltonian with an imaginary part generates damping
(Section~\ref{sec:cartan}).
\item For uniform damping, damped motion is undamped motion at a complex
time. This is the flow of the motions of the target, which come to rest
(Section~\ref{sec:time}).
\item The target is the motions seen at the smallest scale $\lambda_0$, and the state is the target seen against the passive noise. Its
evolution is a Markov semigroup: a transport by the damped flow followed
by a Gaussian smoothing, simply an extra Gaussian average, no new
ingredient. Its infinitesimal form is the Fokker--Planck equation
(Section~\ref{sec:markov}).
\item The diffusion tensor is not chosen: $D=\gamma\Sb$ follows from the damping, the smallest cell and the noise. Read as a force on the target, it is
Einstein's relation (Section~\ref{sec:markov}).
\item The budget follows the state to the thermal cell, and the cell
postulate is kept when the thermal cell is admissible
(Section~\ref{sec:motion}).
\end{enumerate}
Section~\ref{sec:starrec} shows that the same evolution is the complex time acting on states through the star product of a cell. There the thermal scale is the deformation parameter of the product, and what is transported is the distribution of the motions. A reader interested only in the budget may skip that section.

\subsection{Hamiltonians with an imaginary part}\label{sec:cartan}

Friction lowers the scale of a cell, and by Section~\ref{sec:fixed} no
real Hamiltonian can do that. We obtain it from a Hamiltonian with an
imaginary part, such as $(\Omega-i\gamma)\,\varphi$ for the damped
oscillator. This needs one construction.

\paragraph{The double.}
The Hamiltonian field of a complex function does not stay on the real
phase space. We make room for it by treating $z$ and $\zb$ as independent
variables, and write $\wb$ for the second one. The \emph{double} is
\[
\mathfrak D=\C^N\times\overline{\C^N},\qquad\text{with coordinates }(z,\wb),
\]
and phase space is its diagonal $\{w=z\}$. On functions of $(z,\wb)$ the
reflection $f^\tau(z,\wb)=\overline{f(w,\zb)}$ fixes exactly the functions
that are real on phase space. The two brackets of Section~\ref{sec:phase}
extend to the double:
\begin{equation}\label{eq:brackets}
\{f,g\}=-i\sum_j\bigl(\partial_{\wb_j}f\,\partial_{z_j}g
-\partial_{z_j}f\,\partial_{\wb_j}g\bigr),\qquad
(f,g)=\sum_j\bigl(\partial_{\wb_j}f\,\partial_{z_j}g
+\partial_{z_j}f\,\partial_{\wb_j}g\bigr),
\end{equation}
and on the diagonal they are the Poisson and the metric bracket.

\paragraph{Real and imaginary parts.}
The complex quadratic Hamiltonians form the Lie algebra
$\spC=\spR\oplus i\,\spR$. Each splits uniquely into two parts that are
real on phase space,
\begin{equation}\label{eq:split}
H=H_1-iH_2,\qquad H_1=\tfrac12\bigl(H+H^\tau\bigr),\qquad
H_2=\tfrac i2\bigl(H-H^\tau\bigr).
\end{equation}
Let the coordinate $\wb$ move by $\dot{\wb}=\{\wb,H\}$, and let $z$ follow
by complex conjugation, so that the motion stays on phase space. The
brackets~\eqref{eq:brackets} give $\{\wb_j,-iH_2\}=-(\wb_j,H_2)$, so the
imaginary part acts as a metric bracket, and on phase space
\begin{equation}\label{eq:metflow}
\dot F=\{F,H_1\}-(F,H_2).
\end{equation}
The real part generates a Hamiltonian flow and the imaginary part a
gradient flow that descends $H_2$. An evolution with these two brackets is
called \emph{metriplectic} \cite{Morrison}. When $H_2=\wb^T\Gamma z$ with
$\Gamma\ge0$, the gradient flow contracts phase space towards the origin; we call it a
\emph{damping}. The case $\Gamma=\gamma\mathbf 1$ is the dilation of
Section~\ref{sec:conformal}.

\paragraph{In the example.}
The complex Hamiltonian $(\Omega-i\gamma)\,\wb^Tz$ gives
$\dot{\wb}=-(i\Omega+\gamma)\wb$, that is, $\dot z=(i\Omega-\gamma)z$: a
rotation at frequency $\Omega$ and a contraction at rate $\gamma$. This is
the damped oscillator of Proposition~\ref{prop:damped}, written in the
coordinates of its thermal cell.

\subsection{Complex time: the motions, the target and the state}
\label{sec:time}

Under uniform damping, the dissipative flow can be written as Hamiltonian
motion at complex time. This representation is special to the case in
which the Hamiltonian and dissipative generators are multiples of the same
quadratic element.

Let $(J_b,\lb)$ be the thermal cell of Section~\ref{sec:budget}, with
covariance $\Sigma_b=\lb\,g_b^{-1}$ and density $\rho_b$. We use
coordinates in which its shape is standard, so that $g_b(x,x)=2\varphi_b$
with $\varphi_b=\zb^Tz$, written $\wb^Tz$ on the double.

The rotations of the cell (Section~\ref{sec:fixed}) form a copy of
$\fu(N)$. The one generated by $\varphi_b$, which turns every mode at the
same rate, commutes with all the others: it spans the centre of $\fu(N)$.
We call $\varphi_b$ the \emph{central element} of the cell: it spans the centre of the stabiliser $\mathfrak u(N)$, not of $\mathfrak{sp}(2N,\R)$. The oscillator $H_1=\Omega\varphi_b$ and the uniform damping
$H_2=\gamma\varphi_b$ are both multiples of it, so the complex Hamiltonian
of the damped oscillator is a complex multiple of one element,
\begin{equation}\label{eq:casimirH}
\mathsf H=H_1-iH_2=(\Omega-i\gamma)\,\varphi_b .
\end{equation}
Because $H_1$ and $H_2$ are multiples of one element, their flows commute, and a complex factor in front of the Hamiltonian acts as a complex factor in front of the time. The complex time below is a shorthand for these two commuting real flows, the rotation for the time $t$ and the contraction for the time $\gamma t/\Omega$:
\begin{equation}\label{eq:ctime}
z(t)=e^{(i\Omega-\gamma)t}z(0)=e^{i\Omega\theta}z(0),\qquad
\theta=t\Bigl(1+\frac{i\gamma}{\Omega}\Bigr).
\end{equation}
Thus, for uniform damping, the damped flow is exactly the Hamiltonian flow
generated by $\Omega\varphi_b$, evaluated at the complex time $\theta$.
Its real part generates the rotation, while its imaginary part generates
the uniform contraction.

\paragraph{The motions.}
The central rotation generated by $\varphi_b$ and the dilation are related
by the complex structure: the dilation field is $J_b$ applied to the rotation field. In the coordinates of the cell the rotation multiplies $z$ and $\zb$ by opposite phases, and the dilation multiplies both by the same real factor. If the rotation field is split into its holomorphic and antiholomorphic halves, $X=Z+\bar Z$, the dilation field is $i(\gamma/\Omega)(Z-\bar Z)$. So the phase of that rotation and the logarithm of the
scale are the real and imaginary parts of one complex variable, and the
complex time moves along it,
\[
\Omega\,\theta=\underbrace{\Omega t}_{\text{phase}}
+\,i\,\underbrace{\gamma t}_{\text{contraction}} .
\]
On the covariance $\Sigma^\circ$ of a distribution of motions, with
$\Sf_t$ the rotation generated by $H_1$, this is a contraction towards the
apex of the cone of covariances,
\begin{equation}\label{eq:apex}
\Sigma^\circ(t)=e^{-2\gamma t}\,\Sf_t\,\Sigma^\circ(0)\,\Sf_t^T .
\end{equation}
The apex is the degenerate orbit of sharp points: the motions come to
rest. A single motion is at the apex from the start, $a(t)=A_ta$. The weight $\rho^\circ$ of the motions is not a state: no description of the target is as sharp as that, and the entropy of $\Sigma^\circ$, which falls without
end, is not an account of the budget.

\paragraph{The target.}
The target is the motions seen at the smallest scale $\lambda_0$. Its
covariance is $\Sigma^\circ+\lambda_0g_b^{-1}$, and by~\eqref{eq:apex} it
contracts to the smallest cell of the shape $J_b$ and no further. The
damping brings the motions to rest; the smallest cell is not something
that it can contract. So the cell postulate holds for the target at all
times, which it would not under a bare contraction.

\paragraph{The state: the target against the noise.}
The state adds the noise, $\Sigma=\Sigma^\circ+\Sb$ by~\eqref{eq:state}. It
obeys the same contraction, with its centre at the thermal cell:
\begin{equation}\label{eq:centre}
\Sigma(t)-\Sigma_b=e^{-2\gamma t}\,\Sf_t\bigl(\Sigma(0)-\Sigma_b\bigr)\Sf_t^T,
\qquad
\dot\Sigma=L\Sigma+\Sigma L^T
\underbrace{-\,2\gamma\,\Sigma}_{\text{contraction}}
\underbrace{+\,2\gamma\,\Sigma_b}_{\text{restored}} .
\end{equation}
The new term is constant, and it is not a force on the target. The
contraction acts on the whole state at the rate $2\gamma$, including the
share $\Sb$ of the smallest cell and the noise. But both are present,
undiminished, at every registration, and the term $2\gamma\Sb$ restores
what the contraction removed. It is the only term that can raise the
entropy:
\begin{equation}\label{eq:entropyenters}
\dot S=\frac k2\tr\bigl(\Sigma^{-1}\dot\Sigma\bigr)
=\underbrace{-\,2\gamma Nk}_{\text{contraction}}
\;+\;\underbrace{\gamma k\,\tr\bigl(\Sigma^{-1}\Sigma_b\bigr)}_{\text{restored}} .
\end{equation}
For a state of the shape of the thermal cell this is
$\dot S=2\gamma Nk\,(\lb/\lambda-1)\le0$, because $\lambda\ge\lb$. The
entropy falls, more and more slowly, to $S_b$, and at the thermal cell the
two terms cancel. An evolution with both terms, a Hamiltonian part and a
dissipative part with a constant source, is what we call the full
metriplectic evolution.

Equation~\eqref{eq:centre} describes covariances only. The next subsection
constructs the evolution of the states themselves.
Sections~\ref{sec:staraction} and~\ref{sec:metFP} then show where the
cell $\Sigma_b$ sits in the algebra.

\subsection{Markov operators: transport followed by a smoothing}
\label{sec:markov}

In the probabilistic description of a dynamical system~\cite{Accardi} the
evolution of states is given by \emph{Markov operators}: linear maps that
send probability densities to probability densities. A family
$\mathsf M_t$, $t\ge0$, describes a system whose present state determines
its later states when it satisfies the Chapman--Kolmogorov law
$\mathsf M_s\mathsf M_t=\mathsf M_{s+t}$. This is the semigroup law of
a flow, for an evolution that need not be invertible. A deterministic flow
moves each point to a point. A Markov operator may instead move a point to
a probability distribution, and that is how randomness enters.

The formalism of this paper has two operations on states: transport by a
flow, which is deterministic, and measurement through a cell
(Section~\ref{sec:measured}), which smooths. We show that one followed by
the other gives the full evolution, and that its infinitesimal form is the
Fokker--Planck equation.

Let $A$ be a real matrix, $A_t=e^{tA}$ the linear flow $\dot x=Ax$, and
$V_t$, $t\ge0$, a differentiable family of positive semi-definite
covariances with $V_0=0$. Define
\begin{equation}\label{eq:markov}
\mathsf M_t\rho=\mathcal T_{V_t}\,(A_t)_*\rho ,
\end{equation}
with $\mathcal T_{V_t}$ the Gaussian average of Section~\ref{sec:measured}. The state is transported by the flow and then smoothed by a cell of covariance $V_t$. This order is a convention: smoothing first gives the same family with $V_t$ replaced by $A_t^{-1}V_tA_t^{-T}$.

\begin{proposition}[Markov semigroups of cells]\label{prop:markov}
\begin{enumerate}
\item[(i)] Each $\mathsf M_t$ is a Markov operator. On observables it acts
by the dual map
\begin{equation}\label{eq:markovdual}
(\mathsf M_t^*f)(x)=(\mathcal T_{V_t}f)(A_tx)
=\int f\,\rho_{V_t}^{\,A_tx}\,dq\,dp ,
\end{equation}
the smoothing~\eqref{eq:smooth} of $f$ through the cell $V_t$, read along the flow. The
transition probability from a point $x$ in time $t$ is the cell of
covariance $V_t$ centred at $A_tx$.
\item[(ii)] The Chapman--Kolmogorov law holds if and only if
\begin{equation}\label{eq:cocycle}
V_{s+t}=V_s+A_s\,V_t\,A_s^T\qquad(s,t\ge0),
\end{equation}
and then, with $D:=\tfrac12\dot V_0\ge0$,
\begin{equation}\label{eq:Ct}
\dot V_t=AV_t+V_tA^T+2D,\qquad
V_t=\int_0^tA_s\,2D\,A_s^T\,ds .
\end{equation}
\item[(iii)] Under~\eqref{eq:cocycle}, $\rho_t=\mathsf M_t\rho$ solves the
Fokker--Planck equation
\begin{equation}\label{eq:FPgen}
\partial_t\rho=-\partial_a\bigl((Ax)^a\rho\bigr)
+D^{ab}\partial_a\partial_b\rho .
\end{equation}
A cell of centre $a$ and covariance $\Sigma$ is mapped to the cell of
centre $A_ta$ and covariance
\begin{equation}\label{eq:lyapgen}
\Sigma_t=A_t\Sigma A_t^T+V_t,\qquad
\dot\Sigma_t=A\Sigma_t+\Sigma_tA^T+2D .
\end{equation}
\end{enumerate}
\end{proposition}

\begin{proof}
(i) Push-forward and Gaussian averaging are linear and preserve positivity and total mass. For the dual, $\int f\,\mathcal T_{V_t}(A_t)_*\rho=\int(\mathcal T_{V_t}f)\,(A_t)_*\rho
=\int(\mathcal T_{V_t}f)(A_tx)\,\rho(x)$, by the symmetry of $\mathcal T_{V_t}$. (ii) A linear map carries a Gaussian average to a Gaussian average, $(A_s)_*\mathcal T_V=\mathcal T_{A_sVA_s^T}(A_s)_*$. Hence
\[
\mathsf M_s\mathsf M_t\rho=\mathcal T_{V_s}\mathcal T_{A_sV_tA_s^T}(A_{s+t})_*\rho =\mathcal T_{V_s+A_sV_tA_s^T}(A_{s+t})_*\rho ,
\]
because the covariances of successive Gaussian averages add, and a Gaussian average determines its covariance. Differentiating~\eqref{eq:cocycle} in $s$ at
$s=0$ gives the differential equation, whose solution with $V_0=0$ is the
integral; $D\ge0$ because $V_t\ge0=V_0$. (iii) The push-forward satisfies
the continuity equation $\partial_t\rho=-\partial_a((Ax)^a\rho)$, and by
\eqref{eq:smooth} $\mathcal T_{V_t}=e^{\frac12V_t^{ab}\partial_a\partial_b}$, whose derivative at $t=0$ is
$D^{ab}\partial_a\partial_b$. This gives~\eqref{eq:FPgen} at $t=0$, hence
at every time by the semigroup law. The statement on cells is the rule
for linear maps and sums of independent Gaussian variables, and its
derivative uses~\eqref{eq:Ct}.
\end{proof}

So a Markov evolution is a transport followed by a smoothing. The Chapman--Kolmogorov law is the rule~\eqref{eq:cocycle} by which the smoothing cells compose.

\begin{proposition}[The smallest cell and a passive noise give a Markov semigroup]
\label{prop:passive}
Let $A_t=e^{-\gamma t}\Sf_t$, with $\Sf_t$ the flow of $H_b$, and let
$\Sb=\lb\,g_b^{-1}$, $\lb=\lambda_0+\nu$, be the thermal cell. For a distribution $\rho^\circ$ of motions let
$\rho_t=\mathcal T_{\Sb}\,(A_t)_*\rho^\circ$ be the state at the time
$t\ge0$.
\begin{enumerate}
\item[(i)] The states form one orbit of a family of the
form~\eqref{eq:markov}:
\begin{equation}\label{eq:passive}
\rho_t=\mathsf M_t\,\rho_0,\qquad
\mathsf M_t=\mathcal T_{V_t}\,(A_t)_*,\qquad
V_t=(1-e^{-2\gamma t})\,\Sb .
\end{equation}
\item[(ii)] $V_t$ satisfies~\eqref{eq:cocycle} with $D=\gamma\,\Sb$. So
$\mathsf M_t$ is a Markov semigroup, and the state solves the
Fokker--Planck equation~\eqref{eq:FPgen} with $A=L-\gamma$ and this $D$.
\item[(iii)] No other family $V_t$ has the property~(i) for every distribution of motions.
\end{enumerate}
\end{proposition}

\begin{proof}
A linear map carries a Gaussian average to a Gaussian average,
\[
(A_t)_*\mathcal T_{\Sb}=\mathcal T_{A_t\Sb A_t^T}(A_t)_*,\qquad
A_t\Sb A_t^T=e^{-2\gamma t}\Sb ,
\]
the second because $\Sf_t$ preserves $g_b$. Hence
\[
\mathcal T_{V_t}(A_t)_*\rho_0
=\mathcal T_{V_t}\mathcal T_{e^{-2\gamma t}\Sb}(A_t)_*\rho^\circ
=\mathcal T_{V_t+e^{-2\gamma t}\Sb}\,(A_t)_*\rho^\circ ,
\]
which is $\rho_t$ exactly when $V_t+e^{-2\gamma t}\Sb=\Sb$, since a
Gaussian average determines its covariance. This gives (i) and (iii).
For (ii),
$V_s+A_sV_tA_s^T=(1-e^{-2\gamma s})\Sb+e^{-2\gamma s}(1-e^{-2\gamma t})\Sb
=V_{s+t}$, and $D=\tfrac12\dot V_0=\gamma\Sb$; the rest is
Proposition~\ref{prop:markov}.
\end{proof}

In words: the state at the time $0$ already contains the smallest cell and the noise. The contraction acts on everything in it, and reduces their
share to $e^{-2\gamma t}\Sb$. At the time $t$ their share is again $\Sb$,
and $V_t$ is the difference. Nothing accumulates and nothing is moved; the
cell $V_t$ is a matter of bookkeeping between two registrations. With
$\nu=0$ the proposition describes the target itself:
the target $\mathcal T_{\lambda_0g_b^{-1}}(A_t)_*\rho^\circ$ evolves by a Markov semigroup with $D=\gamma\lambda_0\,g_b^{-1}$. The argument
uses only that the flow contracts the thermal cell: for a general linear
flow the same holds with $V_t=\Sb-A_t\Sb A_t^T$, provided this is
positive.

\paragraph{The Fokker--Planck equation.}
Take for the flow the damped oscillator, $A=L-\gamma$, with $L$ the matrix
of the flow of $H_1$. In the coordinates of the thermal cell, where
$\nabla\varphi_b=x$, \eqref{eq:FPgen} and~\eqref{eq:lyapgen} read
\begin{equation}\label{eq:FP}
\dot\rho=\{H_1,\rho\}+\gamma\operatorname{div}(\rho\,\nabla\varphi_b)
+D^{ab}\partial_a\partial_b\rho,\qquad
\dot\Sigma=L\Sigma+\Sigma L^T-2\gamma\Sigma+2D .
\end{equation}
The first equation is the Fokker--Planck equation, and the second is its
second moment, the Lyapunov equation. The three terms are the Hamiltonian
transport, the contraction and the restored noise. In the active reading
this is the equation of Brownian motion, and a process with a linear
drift and a constant $D$, as here, is called an Ornstein--Uhlenbeck
process. Dually, the means $\int F\rho_t=\int F_t\,\rho_0$ are given by
observables that obey
\begin{equation}\label{eq:metFP}
\dot F=\{F,H_1\}-(F,H_2)+D^{ab}\partial_a\partial_bF ,
\end{equation}
the metriplectic flow~\eqref{eq:metflow} with one further term.

\paragraph{The diffusion tensor.}
In Proposition~\ref{prop:markov} the tensor $D$ is free. In the model it
is not. Let $H_1=H_b$. By Proposition~\ref{prop:passive},
\begin{equation}\label{eq:fd}
D=\gamma\,\Sigma_b=\gamma\,\lb\,g_b^{-1},\qquad
V_t=(1-e^{-2\gamma t})\,\lb\,g_b^{-1}.
\end{equation}
With this $D$ the Lyapunov equation is the contraction~\eqref{eq:centre}
about the thermal cell. In the active reading~\eqref{eq:fd} is the
fluctuation--dissipation relation: the ratio of noise to friction is the
covariance of the thermal cell. Einstein obtained it for Brownian motion
by asking that the thermal cell be stationary, $\dot\Sigma=0$ at
$\Sigma=\Sigma_b$ in~\eqref{eq:FP}: a fluid that slows a particle down
also shakes it, and the two effects must balance in equilibrium. Here
nothing is balanced and nothing is imposed. The relation says how much of the share of the smallest cell and the noise the contraction removes in a unit of time, and so how
much each registration restores. Section~\ref{sec:metFP} derives it a third time, from the star product. The active reading, in which the noise is a force on the target, is compared with the model in Section~\ref{sec:other}.

\paragraph{Three averages.}
Three Gaussian averages now occur in a reading, and all are passive.
\begin{itemize}
\item \emph{The smallest cell.} Its covariance $\lambda_0g_b^{-1}$ is the sharpest description of the target.
\item \emph{The noise.} Its cell $\nu g_b^{-1}$ is the error that the
background adds to what is registered. With the smallest cell it makes the thermal cell $\Sb$.
\item \emph{The instrument.} Its cell $\Sigma_a$ is the cell of the recording.
\end{itemize}
The mean of a reading taken after a time $t$ is
\[
\int f\;\mathcal T_{\Sigma_a}\mathcal T_{\Sb}\,(A_t)_*\rho^\circ
=\int f\;\mathcal T_{\Sigma_a}\mathcal T_{V_t}\,(A_t)_*\rho_0 ,
\]
and the covariances add: that of the instrument, that of the thermal
cell, and that of the transported motions. In the second form the
thermal cell appears as the cell $V_t$, which grows with the time elapsed
since the last registration; by~\eqref{eq:markovdual} it acts on
observables exactly as an instrument does. In this sense the smoothing by
the bath is simply an extra Gaussian average, no new ingredient: the same
mathematical operation as a registration through an instrument. None of
the three changes the motions.

Without damping, $\gamma=0$, the cell $V_t$ vanishes: the state is
transported, its entropy is constant and nothing relaxes.

\paragraph{A semigroup, not a group.} The flow $A_t$ of the motions can be inverted. The evolution of the state cannot: for $D\ne0$ undoing
$\mathsf M_t$ would require the deconvolution $\mathcal T_{V_t}^{-1}$,
which does not preserve positivity. The evolution of states is defined
for $t\ge0$ only.

\subsection{The motion of the budget}\label{sec:motion}

We now follow the budget of Section~\ref{sec:budget} along the evolution
of the state. Take $D=\gamma\lb\,g_b^{-1}$ from~\eqref{eq:fd}, with
$\lb\ge\lambda_0$, and $H_1=H_b$. Then
\begin{equation}\label{eq:relaxSigma}
\dot\Sigma=\bigl(L\Sigma+\Sigma L^T\bigr)-2\gamma\bigl(\Sigma-\lb\,g_b^{-1}\bigr) .
\end{equation}
The first bracket moves the cell along its orbit; the second moves it
across the orbits. The theorem is stated for every admissible initial
covariance. The states of the model are those with $\Sigma(0)\ge\Sb$.

\begin{theorem}[Motion of the budget]\label{thm:motion}
Under~\eqref{eq:relaxSigma}:
\begin{enumerate}
\item[(i)] the cell postulate is preserved, and the condition $\lb\ge\lambda_0$ is the condition~\eqref{eq:T0}: the thermal cell must itself be admissible;
\item[(ii)] every covariance tends to the thermal cell,
$\Sigma(t)=\lb g_b^{-1}+e^{-2\gamma t}\,\Sf_t\bigl(\Sigma(0)-\lb g_b^{-1}\bigr)\Sf_t^T$,
with $\Sf_t$ the rotation generated by $H_b$; a balanced cell with $J=J_b$
stays balanced with
\begin{equation}\label{eq:relax}
\lambda(t)=\lb+\bigl(\lambda(0)-\lb\bigr)e^{-2\gamma t};
\end{equation}
\item[(iii)] for such a cell the energy is $E=N\Omega\lambda$ and the excess
decreases monotonically to zero,
\begin{equation}\label{eq:production}
-\dot\Phi_{\mathrm{ex}}=\dot S-\frac{\dot E}{\Tb}
=2\gamma Nk\,\frac{(\lambda-\lb)^2}{\lambda\,\lb}\ \ge\ 0 .
\end{equation}
\end{enumerate}
\end{theorem}

\begin{proof}
(i) By (ii) and $\Sf_tP\Sf_t^T=P$, $\Sigma(t)+i\lambda_0P=e^{-2\gamma t}\Sf_t\bigl(\Sigma(0)+i\lambda_0P\bigr)\Sf_t^T+(1-e^{-2\gamma t})\bigl(\lb g_b^{-1}+i\lambda_0P\bigr)$. Both terms are positive when $\Sigma(0)$ is admissible and $\lb\ge\lambda_0$; if $\lb<\lambda_0$, the limit $\lb g_b^{-1}$ is not admissible. (ii) The rotation $\Sf_t$
preserves $g_b$, so $\Sigma-\lb g_b^{-1}$ obeys the homogeneous equation;
for $\Sigma=\lambda g_b^{-1}$ the Hamiltonian terms cancel, leaving
$\dot\lambda=-2\gamma(\lambda-\lb)$. (iii)
$E=\langle H_b\rangle=N\Omega\lambda$, and by~\eqref{eq:entropy}
$\dot S-\dot E/\Tb=Nk\,\dot\lambda\,(1/\lambda-1/\lb)$; the first equality
is the time derivative of~\eqref{eq:free}, with $\dot{\mathcal F}_b=0$.
\end{proof}

\paragraph{Reading.}
Equation~\eqref{eq:relaxSigma} is the contraction~\eqref{eq:centre} about
the thermal cell. In the model $\lb=\lambda_0+\nu$, so the condition of~(i) holds by
construction. With $\nu=0$ the theorem describes the target, which relaxes
to the smallest cell of the shape $J_b$ and stays admissible. A state of the model starts on the thermal orbit or
above it, and a state of the shape $J_b$ moves straight down to the
thermal cell (Figure~\ref{fig:orbits}). Its entropy falls: as the target
comes to rest, less is left undetermined. Its excess falls too, and it is
the excess, not the entropy, that measures the approach to equilibrium.
In the budget the capacity and $M$ are fixed. The entropy decreases to
$S_b$, the account $\Phi=C-M-S$ increases to $\Phieq$, and the excess and
the energy term $(E-E_b)/\Tb$ both decay to zero: what is known beyond
equilibrium is lost at the rate at which the energy of the target is
dissipated.

The semigroup also acts on admissible covariances below the thermal
cell, which no target produces; for them the entropy would rise. That
half of the theorem belongs to the active reading and is not used.

\paragraph{A displaced target.}
A state need not be centred. By Proposition~\ref{prop:markov}(iii) its
centre moves with the target, $a(t)=A_ta$, and by~\eqref{eq:displaced}
the displacement adds to the excess the term
\[
k\,\frac{g_b\bigl(a(t),a(t)\bigr)}{2\lb}
=e^{-2\gamma t}\,k\,\frac{g_b(a,a)}{2\lb},
\]
because $\Sf_t$ preserves $g_b$. For the sharpest target, a smallest cell centred at $a$, this is the whole excess~\eqref{eq:snr}: the entropy stays at $S_b$, and
\begin{equation}\label{eq:snrdecay}
\Phiex(t)=\frac{E(t)-E_b}{\Tb}=e^{-2\gamma t}\,\Phiex(0) .
\end{equation}
The signal-to-noise ratio of the guiding example decays at twice the
damping rate.

\paragraph{Other shapes.}
A state of another shape does not stay balanced on the way. Its entropy
still decreases monotonically: $\Sf_t$ preserves $\Sb$, so
$\det\Sigma(t)=\det\bigl(\Sb+e^{-2\gamma t}\Sigma^\circ(0)\bigr)$, which
decreases. The inequalities $\Phi\ge0$ and $S\le C-M$ hold along the flow
for states contained in the instrument cell, $\Sigma\le\ea\,g_b^{-1}$,
because containment is preserved: in the Loewner order, if
$\Sigma(0)\le\ea\,g_b^{-1}$ and $\lb\le\ea$, then
$\Sigma(t)=(1-e^{-2\gamma t})\Sb+e^{-2\gamma t}\Sf_t\Sigma(0)\Sf_t^T\le\ea\,g_b^{-1}$
for all $t\ge0$. The same holds with $\lref$ in the place of $\ea$.

A target that is not of the form~\eqref{eq:state}, for instance a smallest cell of another shape, is still admissible and evolves by the same semigroup. But its state need not lie above the thermal cell, and its entropy need not be monotone. For
$N=1$ an admissible covariance of the thermal size, squeezed by a factor
$s$, is not above the thermal cell, and it reaches the scale
$\tfrac12(\sqrt s+1/\sqrt s)\,\lb$ on the way. The excess decreases in
every case, since the relative entropy to a stationary state cannot
increase under a Markov operator that preserves that state (the
data-processing inequality).

\section{Star-algebraic reconstruction of the dissipative semigroup}\label{sec:starrec}

\subsection{The same evolution as a star transport of states}
\label{sec:staraction}

This section can be skipped on a first reading. It is addressed to the reader who knows star products. No knowledge of
thermodynamics is needed beyond the Fokker--Planck equation
of Section~\ref{sec:markov}. It shows that the semigroup of Section~\ref{sec:markov} is the complex
time~\eqref{eq:ctime} acting on states, and that the thermal scale is the deformation parameter of the product. The argument has four steps: the star product of a cell; the star
exponential $E_t$ of the complex Hamiltonian, which plays the role of a
propagator; the object on which $E_t$ acts, which is the state compared with the thermal cell; and the transport itself (Theorem~\ref{thm:star}).
Section~\ref{sec:metFP} then translates the result back into densities. All products below are evaluated on polynomials times the Gaussian $\Pi_b$, where every star product is a finite sum, and on Gaussian states (Proposition~\ref{prop:gaussian}). Positivity is not a property of the algebra: it is checked on the densities, where it holds because the transport is a Markov semigroup.

Let $(J_b,\lb)$ be a balanced cell with $\lb\ge\lambda_0$, with density $\rho_b$ and amplitude $\psi_b=\sqrt{\rho_b}$, and $\star_{\lb}$ its star product, of deformation parameter $\lb$. In this section the scale $\lb$ enters only in that role: we use neither that the cell is the thermal cell of the model nor the relation~\eqref{eq:fd}. Both are derived in Section~\ref{sec:metFP}.

The star product of the cell is the member $\star_{\lb ,K_b}$,
$K_b=-i\,g_b^{-1}$, of the family~\eqref{eq:yoshioka}
(Section~\ref{sec:measured}). It is $\star_{\lb}$, and within this section we write it simply $\star$. The products $\star_\lambda$ of different scales are carried into one another by the dilations of Section~\ref{sec:conformal}: the map $x\mapsto\sqrt{\lambda'/\lambda}\,x$ carries $\star_\lambda$ to $\star_{\lambda'}$ and the cell of the one to the cell of the other. In the complex
coordinates of the cell, extended to the double, it is the normal-ordered
product
\begin{equation}\label{eq:cellprod}
F\star G=m\circ\exp\Bigl(\lb \sum_j\partial_{\wb_j}\otimes\partial_{z_j}
\Bigr)(F\otimes G),\qquad[\wb_j,z_k]_\star=\lb \,\delta_{jk},
\end{equation}
and $[F,G]_\star=i\lb \{F,G\}+O(\lb ^2)$. (It is the product of
\cite{Cells} for the conjugate polarization, because of the
convention~\eqref{eq:coords}.) The scale of the cell appears in it as the
commutator of the coordinates.

\begin{lemma}[The central element in the algebra of the cell]
\label{lem:starfacts}
Let $\Pi_b=e^{-\varphi_b/\lb }$, which on the diagonal is
$(2\pi\lb )^N\rho_b$.
\begin{enumerate}
\item[(i)] $[\varphi_b,F]_\star=i\lb \{\varphi_b,F\}$ exactly, for every
polynomial $F$.
\item[(ii)] $\Pi_b\star\Pi_b=\Pi_b$, and for every polynomial $G$
\begin{equation}\label{eq:euler}
\varphi_b\star(G\,\Pi_b)=\lb \,(z\cdot\partial_zG)\,\Pi_b,\qquad
(G\,\Pi_b)\star\varphi_b=\lb \,(\wb\cdot\partial_{\wb}G)\,\Pi_b .
\end{equation}
\item[(iii)] The star exponential of the central element, defined as in
\cite{Yoshioka} as the solution of $\partial_cF=\varphi_b\star F$, $F|_{c=0}=1$, is
\begin{equation}\label{eq:starexp}
\exp_\star(c\,\varphi_b)
=\exp\Bigl(\frac{e^{\lb c}-1}{\lb }\,\varphi_b\Bigr),\qquad
\exp_\star(c\,\varphi_b)\star\exp_\star(c'\varphi_b)
=\exp_\star\bigl((c+c')\varphi_b\bigr),
\end{equation}
for all complex $c,c'$.
\end{enumerate}
\end{lemma}

\begin{proof}
Since $\varphi_b$ is linear in $\wb$ and in $z$, its star products stop at
first order: $\varphi_b\star F=\varphi_bF+\lb \,z\cdot\partial_zF$ and
$F\star\varphi_b=\varphi_bF+\lb \,\wb\cdot\partial_{\wb}F$. Their difference is
(i), by~\eqref{eq:brackets}. With $F=G\Pi_b$ and
$\lb \partial_{z_j}\Pi_b=-\wb_j\Pi_b$ the terms $\varphi_bG\Pi_b$
cancel, which is~\eqref{eq:euler}. The series for $\Pi_b\star\Pi_b$
is $\sum_r\tfrac1{r!}(\varphi_b/\lb )^r\Pi_b^2=\Pi_b$. (iii) The
function $E(c)=\exp(f(c)\varphi_b)$ satisfies
$\partial_cE=\varphi_b\star E=(1+\lb f)\varphi_bE$ if and only if
$f'=1+\lb f$, and $f(0)=0$ gives $f=(e^{\lb c}-1)/\lb $. The product rule
is the associativity of $\star$; it can also be read off, since
$(1+\lb f)(1+\lb f')=1+\lb f''$.
\end{proof}

The star exponential of the complex Hamiltonian~\eqref{eq:casimirH} is
therefore an explicit Gaussian,
\begin{equation}\label{eq:Et}
E_t:=\exp_\star\Bigl(\frac{t\,\mathsf H}{i\lb }\Bigr)
=\exp_\star\Bigl(\frac{\bar\theta\,H_1}{i\lb }\Bigr)
=\exp\Bigl(-\bigl(1-e^{-(\gamma+i\Omega)t}\bigr)\frac{\varphi_b}{\lb }\Bigr).
\end{equation}
This is an instance of Yoshioka's formula for the star exponential of a quadratic element \cite{Yoshioka}, and it has a geometric form \cite{Spherical}. The central element is the K\"ahler potential of the cell, $\varphi_b=\Phi_b(\wb,z)=\wb^Tz$; by~\eqref{eq:euler} star multiplication by it is transport along the holomorphic half, in the convention~\eqref{eq:coords}, of its Hamiltonian field; and $E_t=\exp\bigl\{[\Phi_b(\wb,e^{-(\gamma+i\Omega)t}z)-\Phi_b(\wb,z)]/\lb \bigr\}$ is the potential carried along that half-flow. It plays the role of a propagator. A state $\Psi$ will be transported from
both sides, $\Psi\mapsto E_t\star\Psi\star E_t^\tau$, the left factor
carrying the $z$-dependence and the right factor the $\wb$-dependence. Two
special cases show what the two parts of the time do.

\paragraph{Real time: reversible transport.}
For $\gamma=0$, $E_t\star E_t^\tau=1$, and by
Lemma~\ref{lem:starfacts}(i) the map
$\Psi\mapsto E_t\star\Psi\star E_t^\tau$ is the Liouville transport by
$H_1$, $\dot\Psi=\{H_1,\Psi\}$. The state is carried by the flow. The map
preserves the star product, and this is the statement, in the algebra,
that real Hamiltonians keep the cell on its orbit.

\paragraph{Imaginary time: a cell, and the temperature.}
For $\Omega=0$, $E_t$ is on the diagonal the density, up to normalisation,
of the cell $(J_b,\lb /(1-e^{-\gamma t}))$. As the imaginary time
grows, this cell descends from infinite scale, where nothing is known, to
the cell of the algebra: $E_\infty=\Pi_b$. The Gibbs weight $e^{-\beta H}$
is the same imaginary shift applied to a state. So one element appears
twice: as a generator it damps, and as a state it is a thermal cell, which
is the cell of the algebra when $kT=\Omega\lb $.

\paragraph{What is transported.}
We now say which object the propagator $E_t$ acts on. It is not the
density $\rho$, and it is not the square root $\sqrt\rho$. It is the state
compared with the thermal cell.

Let $\mathcal T_b=\mathcal T_{\lb g_b^{-1}}$
be the measurement through the cell $(J_b,\lb )$
(Section~\ref{sec:measured}); in the coordinates of the thermal cell
$\mathcal T_b=e^{\lb \partial_z\cdot\partial_{\zb}}$. Attach to the
state the element
\begin{equation}\label{eq:PsiF}
\Psi_\rho=\bigl(\mathcal T_bh\bigr)\,\Pi_b ,\qquad
h=\frac{\rho}{\rho_b},
\end{equation}
of the algebra of the cell. For the thermal cell itself, $\Psi_{\rho_b}=\Pi_b$.

\paragraph{Why the ratio is rewritten.}
The operator $\mathcal T_b$ in~\eqref{eq:PsiF} looks like a measurement,
but here it plays another role. In the family~\eqref{eq:yoshioka} the
cell has two natural products: the normal-ordered product $\star_{\lb ,K_b}$,
$K_b=-ig_b^{-1}$, which is the product $\star$ used here, and the
anti-normal-ordered product $\star_{\lb ,\bar K_b}$, $\bar K_b=+ig_b^{-1}$. By
Yoshioka's formula~\eqref{eq:intertwiner}, the intertwiner between them is
\[
I_{\bar K_b}^{K_b}=\exp\Bigl(\frac{i\lb }{4}\,\partial(2K_b)\partial\Bigr)
=\exp\Bigl(\frac\lb 2\,g_b^{-1}(\partial,\partial)\Bigr)=\mathcal T_b .
\]
So~\eqref{eq:PsiF} reads the ratio $h$ as a symbol in the anti-normal
ordering of the cell and rewrites it in the normal ordering, in which the
star exponentials act. Nothing physical is measured; it is a change of
ordering. Proposition~\ref{prop:generating} gives its meaning in the model. The factor $\tfrac12$ that appears elsewhere has the same origin: the Moyal product lies halfway between the two orderings, so the intertwiner $I_0^{K_b}$ from the Moyal product is a smoothing of covariance $\tfrac\lb 2g_b^{-1}$, while $\mathcal T_b$, which passes from one ordering to the other, has the full covariance $\lb g_b^{-1}$. Section~\ref{sec:metFP} shows that the noise comes from exactly this step: the change of ordering does not commute with the dilation.

We state the theorem for polynomial $h$, where every star product is a
finite sum. Proposition~\ref{prop:gaussian} below extends it to Gaussian
states, and in particular to cells.

\begin{theorem}[Complex time as a two-sided star transport]\label{thm:star}
For $t\ge0$ and $\Psi=G\,\Pi_b$ put
$\Psi_t=E_t\star\Psi\star E_t^\tau$.
\begin{enumerate}
\item[(i)] \emph{Metriplectic transport equation.}
\begin{equation}\label{eq:starmet}
i\lb \,\dot\Psi_t=\mathsf H\star\Psi_t-\Psi_t\star\mathsf H^\tau ,\qquad
\dot\Psi_t=\{H_1,\Psi_t\}
-\frac1{\lb }\bigl(H_2\star\Psi_t+\Psi_t\star H_2\bigr).
\end{equation}
\item[(ii)] \emph{Semigroup law.} Transporting $\Psi_t$ for a further time $s$ gives $\Psi_{t+s}$, by the associativity of $\star$ and~\eqref{eq:starexp}. Written for densities (Proposition~\ref{prop:FPderived}) this is the Markov property of Proposition~\ref{prop:markov}.
\item[(iii)] \emph{Explicit form.} $\Psi_t=G_t\,\Pi_b$ with
\begin{equation}\label{eq:Gt}
G_t(z,\wb)=G\bigl(e^{-(\gamma+i\Omega)t}z,\;e^{(i\Omega-\gamma)t}\wb\bigr)
=G\bigl(e^{-i\Omega\bar\theta}z,\;e^{i\Omega\theta}\wb\bigr):
\end{equation}
the two factors of the double are carried back along the flow at the
complex conjugate times $\bar\theta$ and $\theta$.
\item[(iv)] \emph{Stationary state.} $\Pi_b$ is fixed for all $t$.
\end{enumerate}
\end{theorem}

\begin{proof}
$E_t$ and $E_t^\tau$ are star exponentials of multiples of $\varphi_b$, so
$\partial_tE_t=-\tfrac{i}{\lb }\mathsf H\star E_t$ and
$\partial_tE_t^\tau=\tfrac{i}{\lb }\mathsf H^\tau\star E_t^\tau$, and all
these elements star commute. This gives the first form of
\eqref{eq:starmet}. With $\mathsf H=H_1-iH_2$ and $\mathsf H^\tau=H_1+iH_2$
it becomes $-\tfrac{i}{\lb }[H_1,\Psi_t]_\star
-\tfrac1{\lb }(H_2\star\Psi_t+\Psi_t\star H_2)$, and
$[H_1,\Psi]_\star=i\lb \{H_1,\Psi\}$ by Lemma~\ref{lem:starfacts}(i).
(ii)
$E_s\star(E_t\star\Psi\star E_t^\tau)\star E_s^\tau
=(E_s\star E_t)\star\Psi\star(E_t^\tau\star E_s^\tau)
=E_{s+t}\star\Psi\star E_{s+t}^\tau$. (iii) By~\eqref{eq:euler} left
multiplication by $\exp_\star(c\,\varphi_b)$ acts on $G$ as
$e^{\lb c\,z\cdot\partial_z}$ and right multiplication as
$e^{\lb c\,\wb\cdot\partial_{\wb}}$. For $E_t$,
$\lb c=-(\gamma+i\Omega)t$, and for $E_t^\tau$, $\lb c=(i\Omega-\gamma)t$.
(iv) is (iii) with $G=1$.
\end{proof}

The theorem can be read in five sentences.
\begin{itemize}
\item \emph{A propagator for states.} The state is carried by the star
exponential of the Hamiltonian, which acts as a propagator.
What is transported is a classical state. Nothing in the equation is an
operator acting on another state.
\item \emph{The two brackets are a commutator and an anticommutator.} The
Hamiltonian part of~\eqref{eq:starmet} is the star commutator with $H_1$,
and the dissipative part is the star anticommutator with $H_2$. The
metriplectic pair of brackets is the antisymmetric and the symmetric part
of one product.
\item \emph{The semigroup law comes from associativity.} No kernel has been composed in (ii). The semigroup law is the product rule of star exponentials of one element; it becomes the Markov property only after translation to densities.
\item \emph{Relaxation produces the polarization.} A polynomial $G$ of
degree $m$ in $z$ and $n$ in $\wb$ is multiplied by
$e^{-i\Omega(m-n)t-\gamma(m+n)t}$, so every component except $G=1$ dies
out, at a rate that is a whole multiple of $\gamma$. The limit $\Pi_b$ is
the element that Fronsdal's $\star$-polarization selects, the vacuum of
the algebra \cite{Spherical}. What is imposed there as a condition is
reached here by the dynamics: a state is stationary exactly when it is
the idempotent of the product that carries it.
\item \emph{Dissipation is the failure to be invertible.} For real time
$E_t^\tau$ is the star inverse of $E_t$. For $\gamma>0$ it is not:
$E_t\star E_t^\tau=\exp\bigl(-(1-e^{-2\gamma t})\varphi_b/\lb \bigr)\neq1$.
The evolution is defined for $t\ge0$ only, and the entropy of a state can
change.
\end{itemize}
\begin{proposition}[Gaussian states]\label{prop:gaussian}
Let $\rho=\rho_\Sigma$ be a centred Gaussian density of covariance
$\Sigma>0$, for instance a cell, and let $\Sigma_b=\lb g_b^{-1}$.
Then, written in the variables $(z,\wb)$ of the double,
\begin{equation}\label{eq:PsiGauss}
\Psi_\rho=\exp\bigl(\tfrac12\,x^TMx\bigr)\,\Pi_b,\qquad
M=\Sigma_b^{-1}(\Sigma-\Sigma_b)\Sigma_b^{-1}.
\end{equation}
The formula of Theorem~\ref{thm:star}(iii) carries it to $\Psi_{\rho_t}$
with $\rho_t=\rho_{\Sigma_t}$ and
\begin{equation}\label{eq:gausst}
\Sigma_t-\Sigma_b=e^{-2\gamma t}\,\Sf_t\bigl(\Sigma-\Sigma_b\bigr)\Sf_t^T,
\end{equation}
with $\Sf_t$ the rotation generated by $H_1$. This is the solution of the
Lyapunov equation~\eqref{eq:centre}: a Gaussian state stays Gaussian, and
its covariance contracts towards the cell of the algebra.
\end{proposition}

\begin{proof}
For a Gaussian $e^{-\frac12x^TAx}$ and a covariance $C$ with $1+CA$
invertible, $\mathcal T_Ce^{-\frac12x^TAx}
=\det(1+CA)^{-1/2}e^{-\frac12x^TA(1+CA)^{-1}x}$. Here
$h=(\det\Sigma_b/\det\Sigma)^{1/2}e^{-\frac12x^T(\Sigma^{-1}-\Sigma_b^{-1})x}$
and $C=\Sigma_b$, so $1+CA=\Sigma_b\Sigma^{-1}$. The prefactors cancel and
$\mathcal T_bh=e^{\frac12x^TMx}$ with $M$ as in~\eqref{eq:PsiGauss}. An
entire function of $(z,\wb)$ is determined by its values on the diagonal,
where formula~\eqref{eq:Gt} reads $G_t(x)=G(e^{-\gamma t}\Sf_t^{-1}x)$.
Hence $M_t=e^{-2\gamma t}\Sf_t^{-T}M\Sf_t^{-1}
=\Sigma_b^{-1}(\Sigma_t-\Sigma_b)\Sigma_b^{-1}$, because
$\Sf_t\Sigma_b\Sf_t^T=\Sigma_b$. Undoing $\mathcal T_b$ by the same formula
with $C=-\Sigma_b$ and $1+CA=\Sigma_t\Sigma_b^{-1}$ gives
$h_t=(\det\Sigma_b/\det\Sigma_t)^{1/2}
e^{-\frac12x^T(\Sigma_t^{-1}-\Sigma_b^{-1})x}=\rho_{\Sigma_t}/\rho_b$.
\end{proof}

For Gaussian elements the star products themselves need care: they lie
outside the spaces on which Yoshioka's products are continuous
\cite{Yoshioka}. The proof above uses only the explicit
formula~\eqref{eq:Gt}, whose derivation from~\eqref{eq:euler} rests on
the exact first-order products of $\varphi_b$.

The rule of Section~\ref{sec:measured} is respected throughout. The star
product has transported a state. Observables have not been multiplied with
it: they are functions, their means are integrals against a density, and
their evolution follows by duality.

\begin{proposition}[The algebra holds the motions]\label{prop:generating}
Let $\rho=\mathcal T_{\Sb}\rho^\circ$ be a state of the model, with a
distribution $\rho^\circ$ of motions that has exponential moments of all
orders. Then the function $G=\mathcal T_bh$ of~\eqref{eq:PsiF} is the
generating function of the motions,
\begin{equation}\label{eq:generating}
G(x)=\int\rho^\circ(y)\,\exp\Bigl(\frac{g_b(x,y)}{\lb}\Bigr)\,dy ,
\end{equation}
and the evolution of Proposition~\ref{prop:passive} is the transport formula~\eqref{eq:Gt}: the state $\rho_t=\mathcal T_{\Sb}(A_t)_*\rho^\circ$ has $G_t(x)=G(e^{-\gamma t}\Sf_t^{-1}x)$, the generating function of $(A_t)_*\rho^\circ$. For a Gaussian distribution
of covariance $\Sigma^\circ$,
$G=\exp\bigl(\tfrac12x^T\Sb^{-1}\Sigma^\circ\Sb^{-1}x\bigr)$, which
is~\eqref{eq:PsiGauss}. For a single motion at the point $a$,
$G=e^{g_b(x,a)/\lb}$.
\end{proposition}

\begin{proof}
Since $\rho(x)=\int\rho^\circ(y)\,\rho_b(x-y)\,dy$,
\[
h(x)=\frac{\rho(x)}{\rho_b(x)}
=\int\rho^\circ(y)\,\exp\Bigl(\frac{g_b(x,y)}{\lb}-\frac{g_b(y,y)}{2\lb}\Bigr)dy .
\]
For a linear exponent,
$\mathcal T_b\,e^{c\cdot x}=e^{c\cdot x+\frac12c^T\Sb c}$. With
$c=\Sb^{-1}y$ the exponent $c\cdot x$ is $g_b(x,y)/\lb$ and the second
term is $g_b(y,y)/2\lb$, which cancels the last factor of $h$. Applied to the state $\rho_t$, the same computation gives the generating function of $(A_t)_*\rho^\circ$, which is $\int\rho^\circ(y)\,e^{g_b(x,A_ty)/\lb}dy=G(e^{-\gamma t}\Sf_t^{-1}x)$, because $\Sf_t$ preserves $g_b$. On the diagonal this is~\eqref{eq:Gt}. So the evolution of Proposition~\ref{prop:passive} agrees with the formula of Theorem~\ref{thm:star}(iii), proved there for polynomials, on every state of the model. The Gaussian case is the mean of
$e^{c\cdot y}$ in a Gaussian.
\end{proof}

So the division of labour is exact. The element of the algebra is the
distribution of the motions, and it follows the damped flow with no other
term. The smallest cell and the noise are in the product: their sum $\lb$ is
the deformation parameter, and the thermal cell is the idempotent
$\Pi_b$. Without noise the product is $\star_{\lambda_0}$, the product of
the smallest cell, and the same statement describes the target itself.
The state is recovered by multiplying by $\Pi_b$ and undoing the change
of ordering, and that step is where a term of second order will appear.

\subsection{Back to densities: the noise is in the star product}\label{sec:metFP}

What does Theorem~\ref{thm:star} say about the density itself? The answer
is obtained by undoing the change of ordering $\mathcal T_b$ in~\eqref{eq:PsiF}. It is the semigroup of Section~\ref{sec:markov}, with
one difference: the smallest cell and the noise are not put in separately. Their sum is the deformation parameter of the product.

\begin{proposition}[The star transport is the Fokker--Planck semigroup]
\label{prop:FPderived}
Let $\rho_t=h_t\,\rho_b$ with $h_t$ polynomial. Then
$\Psi_{\rho_t}=E_t\star\Psi_{\rho_0}\star E_t^\tau$ for all $t\ge0$ if and
only if the density obeys the Fokker--Planck equation~\eqref{eq:FP} with
\begin{equation}\label{eq:FPstar}
D=\gamma\,\lb \,g_b^{-1}.
\end{equation}
Equivalently, $\rho_t=\mathsf M_t\rho_0$ for the Markov semigroup of
Proposition~\ref{prop:markov} with $A=L-\gamma$ and
$V_t=(1-e^{-2\gamma t})\,\lb \,g_b^{-1}$.
\end{proposition}

\begin{proof}
By Theorem~\ref{thm:star}(iii) the condition is that $G=\mathcal T_bh$ satisfies
$\dot G=-(\gamma+i\Omega)\,z\cdot\partial_zG
+(i\Omega-\gamma)\,\zb\cdot\partial_{\zb}G$. Since
$\mathcal T_b^{-1}\,z\,\mathcal T_b=z-\lb \partial_{\zb}$,
\[
\mathcal T_b^{-1}(z\cdot\partial_z)\mathcal T_b=z\cdot\partial_z
-\lb \,\partial_z\cdot\partial_{\zb},\qquad
\mathcal T_b^{-1}(\zb\cdot\partial_{\zb})\mathcal T_b=\zb\cdot\partial_{\zb}
-\lb \,\partial_z\cdot\partial_{\zb},
\]
so
\[
\dot h=-i\Omega\bigl(z\cdot\partial_z-\zb\cdot\partial_{\zb}\bigr)h
-\gamma\bigl(z\cdot\partial_z+\zb\cdot\partial_{\zb}\bigr)h
+2\gamma\lb \,\partial_z\cdot\partial_{\zb}h .
\]
The first term is $\{H_1,h\}$ by~\eqref{eq:brackets}, and
$\rho_b\{H_1,h\}=\{H_1,\rho\}$ because $\{H_1,\rho_b\}=0$. The other two
are the Ornstein--Uhlenbeck operator of the bath,
$-\gamma\,x^a\partial_ah+\gamma\lb \,g_b^{ab}\partial_a\partial_bh$, and for
it $\rho_b\bigl(-\gamma x^a\partial_ah+D^{ab}\partial_a\partial_bh\bigr)
=\gamma\operatorname{div}(x\,h\rho_b)+D^{ab}\partial_a\partial_b(h\rho_b)$,
since $D\,d\rho_b=-\gamma\,x\,\rho_b$. This is~\eqref{eq:FP}
with~\eqref{eq:FPstar}. The last statement is
Proposition~\ref{prop:markov}(iii), since a Fokker--Planck equation
determines its semigroup.
\end{proof}

So the Fokker--Planck equation is derived a second time. In the algebra
of the cell the transport of a state is of first order: a flow at a
complex time, the flow of the motions
(Proposition~\ref{prop:generating}). Written for the density of the state
it acquires a term of second order, because the average over the cell,
used here as a change of ordering, does not commute with the dilation.
This is the argument of Proposition~\ref{prop:passive}, read in the
algebra: there the average over the thermal cell did not commute with the damped flow. The complex Hamiltonian supplies the damping, the product supplies the smallest cell and the noise, and $D/\gamma=\lb \,g_b^{-1}$ is the covariance of the
cell of the algebra. The relation~\eqref{eq:fd} is not imposed. Under the
translation $\Psi_\rho\leftrightarrow\rho$, the semigroup law that
associativity gives becomes the Chapman--Kolmogorov
law~\eqref{eq:cocycle}.

\paragraph{The thermal scale as deformation parameter.}
By Theorem~\ref{thm:star}(iii) and~(iv) every state relaxes to the cell
$(J_b,\lb)$ of the product. By Proposition~\ref{prop:kms} that cell is the
Gibbs state of $H_1=\Omega\varphi_b$ at the temperature $k\Tb=\Omega\lb$,
and~\eqref{eq:FPstar} is the relation~\eqref{eq:fd}. So the deformation parameter of the transport is the thermal scale. The inverse temperature in units of the frequency, $\Omega/k\Tb=1/\lb$, is the
central charge of the Heisenberg orbit on which the product lives
\cite{Spherical}. The argument uses the four conditions of
Section~\ref{sec:thispaper}: one shape, one frequency, one damping rate,
and hence a complex Hamiltonian that is a multiple of the central element.
With frequencies $\Omega_j$ the Gibbs state has the symplectic eigenvalues
$kT/\Omega_j$; it is not a balanced cell and is the idempotent of no single product $\star_\lambda$. The anisotropic products $\star_{\lambda,K}$ of Section~\ref{sec:measured} would be needed. The
cell postulate enters through the same cell: the evolution keeps
admissible cells admissible exactly when $\lb\ge\lambda_0$. In the model this holds by construction, and for $\nu=0$ the product is $\star_{\lambda_0}$: its transport is the motion of the target itself.

\subsection{Other readings}\label{sec:other}

The main line of the paper is complete. This subsection collects readings
that a reader may know from elsewhere. None of them is used above.

\paragraph{The Langevin equation.}
The same semigroup~\eqref{eq:markov} is the law of the Langevin equation
\[
\dot x=Ax+\xi(t),\qquad
\langle\xi^a(t)\,\xi^b(s)\rangle=2D^{ab}\,\delta(t-s),
\]
in which $\xi$ is white noise: a fluctuating force, uncorrelated at
different times, of strength $D$. Its solution is
$x(t)=A_tx(0)+\int_0^tA_{t-s}\xi(s)\,ds$. The integral is a Gaussian
variable of mean zero and covariance
$\int_0^tA_{t-s}\,2D\,A_{t-s}^T\,ds=V_t$, by~\eqref{eq:Ct}. In this
reading the noise is a force that acts on the target, as on a Brownian
particle, and the target itself wanders. The two readings give the same
state at every time. They differ in the correlations between
registrations at different times, which this paper does not use: the
errors of a passive noise are independent from one registration to the
next, and the displacements of a Brownian particle are not. This paper
takes the passive reading.

\paragraph{A particle in a fluid.}
Two features separate the model from a particle in a fluid. First, $D$
has full rank: the noise blurs positions and momenta alike, in the shape
$J_b$, as a background noise on both registered quantities does. For a
particle in a fluid the noise acts on the momentum alone, and the
equilibrium is the Gibbs state of the undamped energy $H$ of
Proposition~\ref{prop:damped}; here it is the Gibbs state of $H_0$, and
the two differ at first order in $\gamma/\Omega$. Second, the motions of the target have friction and no fluctuating force. For a particle in a fluid
Einstein's relation excludes that. For a macroscopic target it is the
natural idealisation: its own agitation is negligible beside the
background against which it is registered.

\paragraph{The motions in deformation quantization.}
A damped transport with no noise term is known in deformation
quantization. Dito and Turrubiates \cite{Dito} keep the undamped
Hamiltonian $H$ of Proposition~\ref{prop:damped} and put the friction into
the bracket, by adding a symmetric part to the Poisson bracket, and into
the star product that this bracket generates. Belchev and Walton
\cite{BW} showed that the phase-space function of that scheme then
follows the classical damped flow exactly. This is the flow of the
motions~\eqref{eq:apex}, and a function carried by it alone contracts
towards the origin without limit. In the present paper such a function is
a weight of motions and not a state. What makes a state of it is the smallest cell, which Section~\ref{sec:time} adds. Their aim is the quantization
of the damped oscillator. Ours is not: the star product is used here only
to transport classical states.

\paragraph{Comparison with the damped star product.}
In the notation~\eqref{eq:yoshioka} the product of Dito and Turrubiates
\cite{Dito} and the product of a cell belong to one family
$\star_{\lambda,K}$. Theirs has a real $K$, carried by the momenta and
proportional to the damping rate. Its intertwiner from the Moyal
product~\eqref{eq:intertwinermeasurement} is then a Gaussian with an
imaginary exponent, which is not an average; Belchev and Walton \cite{BW}
note that it cannot be read as a coarse-graining. The product of a cell
has $K=-i\,g_b^{-1}$, and its intertwiner is a positive average over the cell. So the two constructions divide the same
ingredients differently. There the damping is in the product and the
Hamiltonian is real. Here the damping is in the Hamiltonian, as its
imaginary part, and the product holds the smallest cell and the noise. In
both the evolution is two-sided, with a conjugate factor on the right,
because the Hamiltonian that acts is complex \cite{BW}. The difficulties
met there, a product that is not Hermitian, a complex spectrum, and an
evolution that must be modified to keep the phase-space function real,
concern the star product as an algebra of observables. They do not arise
for a transport algebra, and nothing is claimed here about the
quantization of the damped oscillator. A detailed comparison is
in~\cite{PaperII}.

\begin{remark}[An analogy only]\label{rem:optics}
The Fokker--Planck equation~\eqref{eq:FP} with
$D=\gamma(\lambda_0+\nu)\,g_b^{-1}$ has the form of the equation obeyed by
the Wigner function of a quantum oscillator damped by a thermal
reservoir. There the diffusion is proportional to $\bar n+\tfrac12$, with
$\bar n$ the mean number of thermal quanta and $\tfrac12$ the
contribution of the vacuum \cite{IsarSandulescu}. Under the
correspondence $\lambda_0\leftrightarrow\hbar/2$,
$\nu\leftrightarrow\bar n\hbar$, the smallest scale plays the part of the vacuum term and the noise that of the thermal term, and a damped
transport without the term $\lambda_0$, as in \cite{Dito,BW}, is one
without the vacuum term. This is an analogy of form and nothing more. No
quantum formula is used in this paper, $\lambda_0$ is a classical scale, and no claim is made about quantum systems.
\end{remark}

\section{Summary and outlook}\label{sec:summary}

We took Manukian's budget, which is static and general, restricted it to
Gaussian cells registered against a background noise, and followed it in
time. Real Hamiltonians move a cell and leave the budget unchanged; a complex Hamiltonian damps the target and moves the budget. The state, the target seen against a passive noise, contracts to the thermal cell, the excess decays at fixed capacity, and the motion is carried by the star product of one cell, whose deformation parameter is the thermal scale: the smallest scale plus the noise.

A balanced cell has a shape and a size. Reversible motions change the
shape, dissipative motions change the size, and the information budget is
read on the size. In one line each, the four results are:
\begin{enumerate}
\item on balanced cells the entropy labels the coadjoint orbits of the linear canonical group, and $S$ and $M+\Phi$ are proportional to Fisher distances normal to the orbits
(Section~\ref{sec:budget});
\item for quadratic systems a temperature is a cell size,
$\lambda=kT/\Omega$, and admissible thermal cells have $T\ge T_0$ (Section~\ref{sec:conformal});
\item the target damps, and a passive background noise blurs what is
registered: the state, the motions of the target averaged over the thermal cell, which holds the smallest cell and the noise, obeys a Markov semigroup whose diffusion tensor $D=\gamma\Sb$ is not chosen; the cell postulate is preserved, for the target and for the state, and the free energy above
equilibrium decreases to zero
(Sections~\ref{sec:markov}--\ref{sec:motion});
\item the same semigroup is the star exponential of a complex Hamiltonian
acting on states from both sides in the product $\star_{\lb}$ of one cell; what it transports is the distribution of the motions, its semigroup law comes from associativity, and the thermal scale, smallest scale plus noise, is the deformation parameter (Section~\ref{sec:starrec}).
\end{enumerate}
\paragraph{Logical status.}
\emph{Postulated:} the cell postulate with scale $\lambda_0$; the
reference scale $\lref$; registration as a constraint; the regime $\lb\le\ea$; a smallest cell and a passive Gaussian noise of the shape of the Hamiltonian; a damping of the motions with no fluctuating force on them. \emph{Proved within the model:} the budget identities and the
Fisher-orthogonality (Section~\ref{sec:budget}); the amplitude form of the
KMS condition and $T\ge T_0$ for admissible thermal cells
(Section~\ref{sec:conformal}); the Markov semigroup of the smallest cell and a passive noise, with its diffusion tensor, and the relaxation of the budget (Section~\ref{sec:complex}); the star transport, its translation into the
Fokker--Planck equation, and the identity of the thermal scale with
the deformation parameter under the four conditions of
Section~\ref{sec:thispaper} (Section~\ref{sec:starrec}).
\emph{Reinterpretation:} the reading of $\Phi$ as information supplied by
the physics, and of the bath's smoothing as simply an extra Gaussian
average, no new ingredient.

Table~\ref{tab:dictionary} collects the correspondence with the original
formulation, and says for each item how the present paper relates to it.

\begin{table}[ht]
\centering\small
\renewcommand{\arraystretch}{1.25}
\begin{tabular}{@{}>{\raggedright\arraybackslash}p{0.27\textwidth}>{\raggedright\arraybackslash}p{0.45\textwidth}>{\raggedright\arraybackslash}p{0.2\textwidth}@{}}
\toprule
Original formulation (Appendix~\ref{app:manukian}) & On balanced cells &
Relation\\
\midrule
Capacity $C$ & reference orbit $\lref$, fixed by the set-up & same; held
fixed\\
Entropy $S$ & the scale $\lambda$ of the orbit of the cell, which it labels;
proportional to the Fisher distance to the smallest orbit & same; made geometric\\
Known information $M+\Phi$ & proportional to the Fisher distance from the orbit of the cell
to the reference orbit & same\\
Information from measurement, $M$ & the instrument cell replaces the
reference cell: $M=Nk\log(\lref/\ea )$ & restricted: a constraint, no
conditioning\\
Information from the physics, $\Phi$ & $\Phieq$, held by the thermal cell
$(J_b,\lb)$, plus the excess $\Phiex$, the relative entropy to it &
refined: split in two\\
Reversible process, $\Delta\Phi=0$ & motion along an orbit: real
Hamiltonians & same\\
Irreversible process & relaxation of the state to the thermal cell as the target damps: $\Phiex\to0$ & added: a dynamics\\
Organisation, $\Delta\Phi>0$ & would be a net inward motion across orbits
& not studied\\
States added to the system & the entropy states of the bath, weight $e^{s/k}$ & left to \cite{PaperII}\\
$\Delta C\ge0$ & holds with equality: the set-up fixes the reference
orbit & not modelled\\
\bottomrule
\end{tabular}
\caption{The original information budget and its form on balanced
covariance cells. The original formulation is static and allows the
capacity to change; the present paper fixes the capacity and adds a
dynamics.}
\label{tab:dictionary}
\end{table}

\paragraph{Limits.} The assumptions are listed at the end of Section~\ref{sec:oncells}; cells are balanced. Nothing is claimed
about curved phase spaces, unbalanced cells or mode-dependent damping;
about the conditioning of
a state on registered values, and hence about inference or filtering; or
about probabilities computed with a star product.

\paragraph{Outlook.} The continuation \cite{PaperII} collects what this paper leaves out: a noise bound for general diffusions, the separation of the deformation parameter from the instrument and the temperature, the detailed comparison with Dito and Turrubiates, the entropy of the bath as a variable, and an example with a signal of definite rank. Four further directions are left to future work. The first is conditioning. For
Gaussian states it adds precisions where a measurement adds covariances,
and taken naively it violates the cell postulate: updating a smallest cell
on a measurement through another smallest cell gives a cell of half the
scale. A treatment of conditioning must say what accompanies the update,
and this is where the classical and the quantum theory should part.
Second, the same budget can be asked on other coadjoint orbits, in
particular compact ones, where a largest cell exists without a reference
scale; that requires curved phase spaces \cite{Orbits}. Third, unbalanced cells carry one scale per mode. Generic quadratic Hamiltonians belong here too: a damped target still comes to rest against the noise, but the thermal cell is then not the Gibbs state of the Hamiltonian, and a squeeze is carried not by one product but by an isomorphism between the products of the initial and the transported cell \cite[Section~6.2]{Cells}. Fourth, the decomposition $\spC=\spR\oplus i\,\spR$ occurs
in the complex Hamiltonians and in time itself. Multiplying $i\,\spR$ by $i$
is Cartan's duality of symmetric Lie algebras, the Lie-algebra form of the
Wick rotation, and its analytic counterpart is reflection positivity
\cite{NO,JO}. Section~\ref{sec:staraction} suggests that reversible Koopman
transport and noisy relaxation are related in this way. We leave that
interpretation to a separate paper.

\section*{Author contributions}
The collaboration has two parts. N.~Manukian formulated the information
capacity principle, the distinction between information fixed by
measurement and information supplied by the known physics, the information
distribution equation $C=M+\Phi+S$, the reading of $\Delta\Phi$ as a
measure of organisation, and the law $\Delta C\ge0$
(Appendix~\ref{app:manukian}). C.~A.~Alcalde developed the geometric and
dynamical formulation in Sections~\ref{sec:setting}--\ref{sec:starrec}:
covariance cells and their coadjoint orbits, the orbit form of the budget,
the conformal form of the KMS condition, the description of relaxation by
Markov operators, and the star transport at complex time with the Fokker--Planck equation derived from it. Both authors discussed how the equation should
be read on cells, including the reading of a registration as a constraint
on the admissible cells, by which $M$ is separated from $\Phi$
(Section~\ref{sec:oncells}, Remark~\ref{rem:convention}), the restriction
of measurement to the registration of values, and the examples. Both
authors approved the final manuscript.

\section*{Use of generative AI}
The large language model Claude (Anthropic) was used throughout the
preparation of Sections~\ref{sec:intro}--\ref{sec:summary}. Working from
the authors' ideas, sources and instructions, it proposed formulations and
the organisation of the text, carried out and checked many of the
computations, including several proofs, ran numerical checks of selected
identities, and drafted most of the \LaTeX{} text. The research program,
the guiding ideas, the choice of setting and of interpretation, and the
decisions on what to claim are the authors'. Every statement was reviewed
by the authors, who take full responsibility for the content, including
any errors. Appendix~\ref{app:manukian} reproduces N.~Manukian's manuscript
and was not altered beyond its typesetting.

\appendix
\section{Information in Physical Systems}\label{app:manukian}
\begin{center}\textbf{by Narbik Manukian}\end{center}

\noindent\emph{This appendix reproduces N.~Manukian's manuscript
Information in Physical Systems, written before the present collaboration;
it is the source of the information capacity principle and of the
information distribution equation. Its text has not been changed. Only the
typesetting of the formulas has been adapted; the information contained in
the physics of the system is denoted $\Phi$. Within the appendix, $N$ is the
number of states and later the number of particles, $H$ the external field
and $h$ the spin energy and, in the ideal-gas entropy, Planck's constant.}

\subsection*{Abstract}

A statistical physical system can be viewed from the perspective of the
information that is stored in the values of its parameters. The information
can be categorized into various forms, and the distribution of this
information can be expressed with an equation that describes the relationship
between the various forms of information and the flow of information from one
form to another, similar to the distribution of energy and its flow from one
form to another. The information distribution equation coupled with the
second law of Statistical Mechanics forms a set of equations that describe a
statistical system from the perspective of information content and flow. The
standard Ising Model and the ideal gas serve as examples to illustrate these
equations and the flow of information.

\subsection*{Approach}

A statistical physical system consists of a set of parameters that determine
the specific state of the system. Each of the parameters that describe the
statistical system can have a number of values, and if the number of values
are finite, then the number of possible states $N$ of the system defines the
volume of the phase space available to the system. To interpret this from the
perspective of information, each possible value of each parameter can be
considered as a unit of information, and the total number of states
determines the total amount of information that can be contained in the
system, or equivalently the total number of distinct messages that can be
encoded into the system. The capacity $C$ of the system can be defined in
terms of this volume, or the total number of possible states of the system:
\[
C=k\log N
\]
where, $k$ is Boltzmann's constant. The entropy of the system is defined as
usual:
\[
S=-k\sum_i^N p_i\log p_i
\]
where $p_i$ is the probability that the system is in a particular state $i$,
and the sum is over all possible states.

Statistical systems are characterized by the lack of knowledge about the
specific values of the system parameters, a lack of knowledge about which of
the possible states the system is in. The entropy can be interpreted as a
measure of the amount of information that is not known. If nothing is known
about the system, then the probability of being in any state must be the
same, because any difference in the probabilities of the states would
constitute some form of knowledge about the system. In this case, the entropy
is equal to the capacity, confirming that all the information carried by the
system is unknown:
\[
\sum_i^N p_i=1,\qquad p_i=1/N,
\]
\[
S=-k\sum_i^N p_i\log p_i=k\log N=C .
\]

As an illustration, consider the 1-D Ising spin lattice of $n$ spins, with no
external field, and no spin-spin interactions. Each spin can be in one of two
states with equal probability, so the total number of states is $N=2^n$, and
the information capacity is
\[
C=kn\log 2,
\]
where $\log 2$ can be considered as a unit of information in this system.
Since each state of the system is equally probable, the entropy is equal to
the capacity as shown above.

Now, there are two ways to gain information about a physical system. The
first is to make a measurement or a set of measurements. Let $M$ signify the
information gained by such measurements. The amount of information gained by
measurement reduces the entropy because it reduces what is not known. As an
example, consider the spin lattice, described above, where a single
measurement of one spin is made. Then, the value of that spin is known and
\[
M=\log 2,\quad\text{and thus}\quad S=(n-1)\log 2 .
\]
One can make more measurements of individual spins or more global
measurements, such as the magnetization of the system, and each measurement
increases our knowledge of the system and decreases the entropy. If the total
magnetization of the system and its direction is found, then this fixes the
number of up and down spins and allows only states which have configurations
that result in this magnetization. The amount of information gained is equal
to the number of states that are not allowed, and the entropy counts only the
states that are allowed. In other words, we know that the system is not in
the forbidden states, but do not know which of the allowed states it is in.

The second way to gain information is to know something about the physics
that governs the system. Let $\Phi$ be the amount of information contained in
the knowledge of the physics of the system. Knowledge of the physics of the
system can change the probabilities of the various states. Since the maximum
entropy occurs when the probabilities of all the states are equal, then
changing the probability of the different states of the system will reduce
the entropy. To illustrate this, consider the same spin lattice but with an
external field $H$ in the up direction and in contact with some heat bath at
temperature $T$. Now, the energy of each spin is $-h$ if it is up or aligned
with the field and $+h$ if it is down, where $h=-\mu\cdot H$, and $\mu$ is
the magnetic moment of each spin. The probability of the state of each spin
is:
\[
p=\frac{e^{-h/kT}}{e^{-h/kT}+e^{h/kT}}\ \text{ for down spin and }\
p=\frac{e^{h/kT}}{e^{-h/kT}+e^{h/kT}}\ \text{ for up spin.}
\]
The partition function is
\[
Z=\bigl(e^{-h/kT}+e^{h/kT}\bigr)^n=\bigl(2\cosh(h/kT)\bigr)^n .
\]
The capacity is the same as before, since all states are still available to
the system:
\[
C=kn\log 2 .
\]
But the entropy is not the same:
\[
S=k\log Z-\frac1T\frac{\partial}{\partial\beta}\log Z,\quad\text{where }
\beta=1/kT,
\]
\[
S=nk\log 2+nk\bigl\{\log(\cosh(h/kT))-(h/kT)\tanh(h/kT)\bigr\}.
\]
This shows that the entropy is less that the capacity even in the absence of
any measurements,
\[
S<C,
\]
and the difference is the information gained by our knowledge of the system
physics:
\[
\Phi=C-S=nk\bigl[(h/kT)\tanh(h/kT)-\log(\cosh(h/kT))\bigr].
\]

Given the two ways of gaining information about a system, and that the
entropy represents what is not known, leads to the following general
information distribution equation:
\[
C=M+\Phi+S .
\]
This equation states that the total amount of information that a physical
system contains $C$ is distributed into two forms of known information, the
measured information $M$, and the information contained in the physics of the
system $\Phi$, and the unknown information, the entropy $S$.

The information stored in the physics of the system can be derived from the
above equation and defined as:
\[
\Phi=k\sum_i^N p_i\,(\log p_i-\log\bar p)\ \ge\ 0,
\]
Where $\bar p=1/N$ is the average probability of states. This is akin to a
deviation measure, but without the usual squaring that occurs in the standard
deviation. Thus, the information stored in the physics of the system is the
weighted average difference of the log of the probabilities of the states
from the log of the average probability.

To explain the significance of the new quantity $\Phi$, consider a physical
system that undergoes some change in the absence of any measurements, $M=0$:
\[
\Delta C=\Delta\Phi+\Delta S\quad\text{or}\quad
\Delta\Phi=\Delta C-\Delta S .
\]
Consider further an irreversible process, where $\Delta C>0$ and
$\Delta S>0$. There are three possibilities for $\Delta\Phi$:
\[
\Delta\Phi<0,\qquad \Delta\Phi=0,\qquad\text{and}\qquad \Delta\Phi>0 .
\]
The first corresponds to the destruction of some physical structure, since it
represents a net decrease in the constraints on the system due to the physics
of the system. The second constitutes no change. The third corresponds to the
organization of the system or the formation of some new structures, since it
introduces greater constraints on the system. Thus, $\Delta\Phi$ serves as a
measure of what happens to localized structures in a physical system, whether
they disintegrate, remain the same, or form new structures. Therefore, it is
a measure of the change in the organization of the system, or the amount of
information contained in the physics that governs and constrains the system.

The information distribution equation can be added to the second law of
Statistical Mechanics for both the entropy $S$ and the capacity $C$ to form
the set of equations governing the flow of information in statistical
systems:
\begin{align*}
\Delta S&\ge 0\\
\Delta C&\ge 0\\
C&=M+\Phi+S .
\end{align*}
The reason that the capacity of an isolated system cannot decrease is the
same as that of the entropy, and the argument for this will not be repeated
here.

To illustrate the irreversible case in which local organized structures are
formed, i.\,e.\ $\Delta\Phi>0$, consider a mixture of electrons and protons
in a volume $V_1$ at a high enough temperature $T_1$ such that the
equilibrium state remains largely a plasma of free electrons and protons.
Then, the gases are allowed to undergo two processes: First, they expand
adiabatically to a much larger volume $V_2$ at $T_2$ coming to equilibrium in
a more dilute mixture. Next, the gases undergo the transition
\[
e^-+p^+\to H+\gamma
\]
forming Hydrogen atoms and releasing photons enclosed in $V_2$. The first
process is reversible since it is adiabatic, and thus does not form any new
structures, but the second process is irreversible and does form new
structures, namely the Hydrogen atoms. In the first process, the change in
the capacity and entropy are both zero and therefore the information
contained in the physics does not change:
\[
\Delta\Phi=\Delta C-\Delta S
=\Delta C_e+\Delta C_p-\Delta S_e-\Delta S_p=0 .
\]
In the second, irreversible process, there is a decrease in the entropy due
to the combination of the electron and proton gases into Hydrogen atoms. The
entropy of an ideal monatomic gas of mass $m$ in a volume $V$ and temperature
$T$ can be applied to the electrons, protons and the Hydrogen atoms
independently:
\[
S=Nk\Bigl[\ln\frac VN+\frac32\ln\Bigl(\frac{4\pi mkT}{h^2}\Bigr)
+\frac52\Bigr].
\]
The decrease in the entropy from a gas of $N$ electrons and $N$ protons to a
gas of $N$ Hydrogen atoms occurs without a change in volume:
\[
\Delta S(p+e\to H)=-Nk\Bigl[\ln\frac VN
+\frac32\ln\Bigl(\frac{m_em_pT_i^2}{m_hT_f}\Bigr)\Bigr],
\]
where $m_e$, $m_p$, and $m_h$ are the masses or the electron, proton and
Hydrogen, respectively, and $T_i$ and $T_f$ are the initial and final
temperatures. This drop in entropy is offset by the greater increase in
entropy due to the formation of a photon gas:
\[
\Delta S_\gamma=\frac{4NE_b}{3T_f},
\]
Where $E_b$ is the binding energy of Hydrogen ($13.6\,$eV). Therefore, the
total entropy change is:
\[
\Delta S=\frac{4NE_b}{3T_f}-Nk\Bigl[\ln\frac VN
+\frac32\ln\Bigl(\frac{m_em_pT_i^2}{m_hT_f}\Bigr)\Bigr]
\]
Thus the increase in the information constrained in the physics of the system
is equal to the drop in the entropy due to the combination of the electrons
and protons:
\[
\Delta\Phi=Nk\Bigl[\ln\frac VN
+\frac32\ln\Bigl(\frac{m_em_pT_i^2}{m_hT_f}\Bigr)\Bigr].
\]
It does not include the increase in the entropy due to the formation of the
photons, since the capacity also increases by the same amount.

\subsection*{Conclusion}

The three set of equations presented here constitute a description of
statistical systems from the perspective of information content and flow. The
information distribution equation augments the standard Boltzmann equations
of Statistical Mechanics. The introduction of known information through
knowledge of the physics of the system provides a method for measuring the
formation or destruction of localized structures in statistical systems as
they undergo irreversible processes.

\section{Glossary and symbols}\label{app:glossary}

\subsection{Glossary}\label{sec:glossary}

The glossary lists only the terms that this paper uses in a specific
sense.

\begin{description}
\setlength{\itemsep}{1pt}\setlength{\parskip}{0pt}
\item[Cell.] A Gaussian state whose symplectic eigenvalues are all equal:
a \emph{shape} $J$ and a \emph{scale} $\lambda$, with covariance
$\lambda g_J^{-1}$. Reversible motions change the shape; dissipative
motions change the scale (Section~\ref{sec:setting}).
\item[Cell postulate.] No state is sharper than a cell of scale $\lambda_0$, the \emph{smallest cell}.
\item[Thermal cell.] The cell $(J_b,\lb)$: the shape of the Hamiltonian and the scale $\lb=\lambda_0+\nu$, smallest scale plus noise. Its temperature is $T_b=\Omega\lb/k$ by definition. It is the state of a target at rest, the Gibbs state of $H_b$, and the idempotent of $\star_{\lb}$ (Definition~\ref{def:thermal}).
\item[Motions, target, state.] A motion is a solution of the damped
equation, a point of phase space; motions enter through a mixing weight $\rho^\circ$, which is not a state. The target is the mixture of smallest cells with that weight; the sharpest target is a smallest cell. The state is the
target seen against the noise, $\rho=\mathcal T_{\Sb}\rho^\circ$. The
budget refers to states.
\item[Capacity $C$, known information $M+\Phi$.] $C$ is the entropy of the
reference cell; $M+\Phi=C-S$. On cells a registration replaces the
reference cell by the instrument cell, and $M=Nk\log(\lref/\ea )$
(Section~\ref{sec:oncells}).
\item[Local entropy $\mathcal S(x)$.] The information carried by the point $x$, $-k\log$ of the density in smallest cells; its mean is $S$, and for the thermal cell it is $S_b+(H_b(x)-E_b)/T_b$ (Section~\ref{sec:budget}).
\item[Excess $\Phi_{\mathrm{ex}}$.] The relative entropy of the state to
the thermal cell: what is known beyond equilibrium.
\item[Measurement.] The registration of values through an instrument
cell: a function is averaged over that cell (Section~\ref{sec:measured}).
\item[Conditioning.] The update of a state on a registered value. Not
considered in this paper.
\item[Set-up, registration.] The set-up fixes which states are possible,
and so the capacity. A registration is the recording of values through an
instrument; it restricts which states are admissible and leaves the
capacity unchanged.
\item[Budget, accounts.] The capacity $C$ and the three quantities $M$,
$\Phi$, $S$ among which it is distributed.
\item[Orbit.] The cells of one scale, that is, of one entropy: a coadjoint
orbit of the linear canonical group. Not the trajectory of a point.
\item[Casimir function.] A function constant on every coadjoint orbit. On balanced cells the entropy is one: it labels the orbits.
\item[Central element.] The quadratic function $\varphi_b$ of the thermal cell that generates the rotation turning every mode at the same rate; it spans the centre of the stabiliser $\mathfrak u(N)$ of the cell.
\item[Complex time.] $\theta=t(1+i\gamma/\Omega)$: damped motion is
undamped motion at this time (Section~\ref{sec:time}).
\item[Star transport.] The evolution
$\Psi\mapsto E_t\star\Psi\star E_t^\tau$ of a state by the star
exponential of a complex Hamiltonian (Section~\ref{sec:staraction}).
\item[Product of a cell $\star_\lambda$.] The star product of the cell of scale $\lambda$, whose deformation parameter is $\lambda$. The relaxation is carried by $\star_{\lb}$ (Section~\ref{sec:starrec}).
\end{description}

\paragraph{Standard terms of thermodynamics and probability.}
\begin{description}
\setlength{\itemsep}{1pt}\setlength{\parskip}{0pt}
\item[Bath.] The source of the background noise. The noise is passive: it
blurs the registered values and does not act on the target. Only its shape $J_b$ and its level $\nu$ enter, through $\lb=\lambda_0+\nu$ and $T_b=\Omega\lb/k$. No thermodynamics of the bath is assumed.
\item[Gibbs state.] The equilibrium state $e^{-H/kT}/Z$; the state of largest entropy at given mean energy. In the model it is the thermal cell.
\item[KMS condition.] A characterisation of the Gibbs state by an identity
between Poisson brackets, without the normalisation $Z$
(Section~\ref{sec:lich}).
\item[Relative entropy.] $D(p\Vert q)=\int p\log(p/q)\ge0$: how far $p$ is
from a reference state $q$.
\item[Free energy.] $\mathcal F=E-TS$. As the target damps it can only
decrease, and it is smallest in the Gibbs state.
\item[Fokker--Planck equation.] The evolution equation of a probability
density under a drift and a diffusion; here, of the state of a damped target seen against the noise (Section~\ref{sec:markov}).
\item[Fluctuation--dissipation relation.] The relation
$D=\gamma\,\Sb$ between the diffusion tensor and the damping rate. In the model it follows from the smallest cell and the passive noise and is not assumed (Proposition~\ref{prop:passive}).
\item[Markov semigroup.] A family of maps $\mathsf M_t$, $t\ge0$, of
probability densities with $\mathsf M_s\mathsf M_t=\mathsf M_{s+t}$: the
future depends on the present state only.
\end{description}

\subsection{Symbols}\label{sec:symbols}

The table lists the symbols used in more than one section. Symbols used in
one section only are defined where they appear, and the appendix keeps
the notation of its author.

{\small
\renewcommand{\arraystretch}{1.1}
\setlength{\tabcolsep}{4pt}
\noindent
\begin{tabular}{@{}>{\raggedright\arraybackslash}p{0.22\textwidth}>{\raggedright\arraybackslash}p{0.62\textwidth}>{\raggedright\arraybackslash}p{0.11\textwidth}@{}}
\toprule
Symbol & Meaning & Where\\
\midrule
$C,\ M,\ \Phi,\ S$ & capacity, information from registration, information from the physics, entropy & \S\ref{sec:finite}\\
$\Phieq,\ \Phiex,\ S_b$ & equilibrium and excess parts of $\Phi$; entropy of the thermal cell & \S\ref{sec:finite}, \S\ref{sec:oncells}\\
$\mathcal S(x),\ \mathcal S_b(x)$ & local entropy of a cell and of the thermal cell & \S\ref{sec:budget}\\
$N,\ x=(q,p)$ & number of degrees of freedom; point of phase space $\R^{2N}$ & \S\ref{sec:oncells}\\
$\omega,\ P,\ \{\,,\},\ (\,,)$ & symplectic form, Poisson tensor $\omega^{-1}$, Poisson bracket, metric bracket & \S\ref{sec:phase}\\
$z,\ \varphi$ & complex coordinates $(q-ip)/\sqrt2$, potential $\tfrac12\sum_j(q_j^2+p_j^2)$ & \S\ref{sec:phase}\\
$J,\ g_J,\ \lambda,\ \Sigma$ & shape, its metric, scale and covariance $\lambda g_J^{-1}$ of a cell & \S\ref{sec:oncells}\\
$\lambda_0,\ \lref,\ \lb,\ \ea$ & smallest, reference, thermal and instrument scales & Tab.~\ref{tab:scales}\\
$\rho_{J,\lambda},\ \psi_{J,\lambda},\ \rho_\Sigma$ & density and amplitude of a cell; Gaussian density of covariance $\Sigma$ & \S\ref{sec:states}\\
$\rho^\circ,\ \Sigma^\circ$ & distribution and covariance of the motions; target $\mathcal T_{\lambda_0g_b^{-1}}\rho^\circ$; state $\rho=\mathcal T_{\Sb}\rho^\circ$, $\Sigma=\Sigma^\circ+\Sb$ & \S\ref{sec:oncells}\\
$\nu$ & level of the background noise; $\lb=\lambda_0+\nu$ & \S\ref{sec:oncells}\\
$J_b,\ g_b,\ \Sb,\ \rho_b,\ \psi_b$ & shape, metric, covariance, density and amplitude of the thermal cell & \S\ref{sec:oncells}\\
$\Sigma_a,\ \mathcal T_\Sigma$ & covariance of an instrument; measurement through a cell of covariance $\Sigma$ & \S\ref{sec:measured}\\
$\Omega,\ H_b,\ T_b,\ T_0$ & frequency and Hamiltonian of the model, temperature $\Omega\lb/k$ of the thermal cell; lowest admissible thermal temperature $\Omega\lambda_0/k$ & \S\ref{sec:oncells}\\
$E,\ E_b$ & mean energy of $H_b$ in a cell and in the thermal cell & \S\ref{sec:oncells}\\
$\Omega_0,\ \gamma,\ H,\ H_0$ & frequency without friction, friction rate, mechanical energy, $H+\gamma qp$ & \S\ref{sec:dilation}\\
$\Sf_t$ & linear canonical flow of a real quadratic Hamiltonian & \S\ref{sec:fixed}\\
$H_1,\ H_2,\ \mathsf H$ & Hamiltonian and dissipative parts, $\mathsf H=H_1-iH_2$ & \S\ref{sec:cartan}\\
$\varphi_b,\ \theta$ & central element of the thermal cell; complex time & \S\ref{sec:time}\\
$\mathsf M_t,\ V_t,\ D$ & Markov operator, its smoothing cell, diffusion tensor & \S\ref{sec:markov}\\
$\star_{\lambda,K},\ I_{K_1}^{K_2}$ & Yoshioka's star product with parameter $\lambda$ and symmetric part $K$, and intertwiner & \S\ref{sec:measured}\\
$\star_\lambda,\ \star_{\lb},\ K_b$ & star product of the cell of scale $\lambda$; of the thermal cell, $K_b=-ig_b^{-1}$ & \S\ref{sec:staraction}\\
$\exp_\star,\ E_t,\ \Pi_b$ & star exponential, propagator, star projector $e^{-\varphi_b/\lb}$ & \S\ref{sec:staraction}\\
$\Psi,\ h$ & state in the algebra, ratio $\rho/\rho_b$ & \S\ref{sec:staraction}\\
\bottomrule
\end{tabular}
}


\end{document}